\documentclass[11pt]{article}
\usepackage[a4paper,margin=1in]{geometry}
\usepackage{amssymb,mathtools,amsthm}
\usepackage{graphicx,subfigure,float}
\usepackage[colorlinks=true,linkcolor=blue,citecolor=blue,urlcolor=blue]{hyperref}

\floatstyle{ruled}
\newfloat{algorithm}{htbp}{loa}
\floatname{algorithm}{Algorithm}
\newtheorem{theorem}{Theorem}
\newtheorem{lemma}{Lemma}
\newtheorem{proposition}{Proposition}
\newtheorem{definition}{Definition}
\theoremstyle{remark}
\newtheorem{remark}{Remark}
\newtheorem{example}{Example}

\DeclareMathOperator*{\argmin}{arg\,min}
\DeclareMathOperator{\dist}{dist}
\DeclareMathOperator{\rank}{rank}
\def\norm #1{\left\|#1\right\|}
\def\twon #1{\left\|#1\right\|_2}
\def\onen #1{\left\|#1\right\|_1}
\def\frobn #1{\left\|#1\right\|_{\text{F}}}
\def\twoinfn #1{\left\|#1\right\|_{2,\infty}}
\def\abs #1{\left|#1\right|}
\def\inp #1{\left\langle#1\right\rangle}
\def\st{\text{ subject to }}
\def\equ #1{\begin{equation}#1\end{equation}}
\def\equs #1{\begin{equation*}#1\end{equation*}}
\def\sbra #1{\left(#1\right)}
\def\mbra #1{\left[#1\right]}
\def\lbra #1{\left\{#1\right\}}
\def\diag #1{\text{diag}#1}
\def\tr #1{\text{tr}#1}

\title{Fast and Provable Spectral Super-Resolution via Low-Rank Hankel-Toeplitz Matrix Factorization}
\author{
	Xunmeng Wu,
	Zai Yang,
	Jian-Feng Cai,
	Zongben Xu
}
\date{}

\begin{document}
\maketitle

\begin{abstract}
	Spectral super-resolution aims to estimate the frequencies and amplitudes of a few complex sinusoids from a subset of equispaced samples of their superposition. Existing methods often suffer from high computational costs or fail to exploit the undamped structure of complex sinusoids. In this paper, we propose a low-rank factorization model for a positive semidefinite block matrix with Hankel and Toeplitz submatrices that fully exploits the underlying signal structure. To solve the resulting nonconvex optimization problem, we develop a fast projected gradient descent algorithm, termed HTGD, with a tailored initialization. Under incoherence and suitable sample size conditions, we prove that HTGD converges linearly to the true signal with high probability. Extensive numerical experiments demonstrate the effectiveness and computational efficiency of HTGD.
\end{abstract}


\section{Introduction} \label{sec:introduction}
Super-resolution aims to recover fine-scale information from low-frequency measurements \cite{candes2014towards}.
For a small number of point sources, the goal is to estimate their locations and complex amplitudes from a finite number of low-frequency Fourier samples.
Since the Fourier transform of a point source is a complex exponential, this problem can be equivalently formulated as recovering the frequencies and amplitudes of a superposition of complex sinusoids.
This formulation, known as spectral super-resolution, is closely related to classical spectral analysis \cite{stoica2005spectral}.
Specifically, consider a signal $\boldsymbol{x}_\star \in \mathbb{C}^N$ with uniformly spaced samples
\equs{
	x_{\star,j}
	= \sum_{k=1}^r s_k^\star e^{-\mathrm{i}2\pi f_k^\star j},
}
for $j = 0,\ldots,N-1$, where $f_k^\star \in [0,1)$ and $s_k^\star \in \mathbb{C}$ are the unknown normalized frequencies and complex amplitudes, respectively, and $\mathrm{i} = \sqrt{-1}$.
The signal is spectrally sparse when $r \ll N$ and undamped because each sinusoidal component has constant amplitude.

In this paper, we study spectral super-resolution from partial observations of $\boldsymbol{x}_\star$.
The undamped spectrally sparse model arises in array processing \cite{yang2018sparse} and wireless communications \cite{tse2005fundamentals}, where physical constraints often limit the number of available samples.
For example, a sparse linear array provides measurements only at its active sensor locations \cite{yang2018sparse}.
Specifically, we observe $\mathcal{P}_{\Omega}(\boldsymbol{x}_\star)$, where $\Omega \subset \lbra{0,\ldots,N-1}$ is the sampling index set with $\abs{\Omega} = m < N$, and $\mathcal{P}_\Omega$ denotes the sampling operator that weights each entry by its multiplicity in $\Omega$.
Our goal is to estimate the frequency amplitude pairs $\lbra{(f_k^\star,s_k^\star)}_{k=1}^r$ from the partial observations $\mathcal{P}_{\Omega}(\boldsymbol{x}_\star)$.

Direct estimation of these parameters is challenging because the signal depends nonlinearly on the continuously valued frequencies. Nonlinear least squares is a natural approach, but the resulting problem is highly nonconvex and the related algorithms are sensitive to initialization.
Global exact recovery guarantees for this approach are difficult to establish.

An alternative is to first recover the signal and then estimate its frequencies and amplitudes.
This leads to the signal recovery problem
\equs{
	\min_{\boldsymbol{x} \in \mathbb{C}^N} \text{loss}\sbra{\boldsymbol{x},\mathcal{P}_{\Omega}(\boldsymbol{x}_\star)}
	\quad \st \boldsymbol{x} \in S_0,
}
where the set of undamped spectrally sparse signals
\equs{
	S_0 :=
	\lbra{ \boldsymbol{x}  \in \mathbb{C}^N:
		x_j = \sum_{k=1}^r s_k e^{- \mathrm{i} 2\pi f_k j},
		\ f_k \in [0,1),\ s_k \in \mathbb{C}}.
}

The constraint $\boldsymbol{x} \in S_0$ remains difficult to handle directly because of its nonlinear parameterization.
We therefore seek an alternative constraint that is easier to tackle computationally.
A natural approach is to use matrix models that relate spectral sparsity to low-rank Toeplitz \cite{chao2017semidefinite,tang2013compressed,yang2016vandermonde,yang2018sparse} or Hankel structures \cite{andersson2014new,cai2018spectral,cai2019fast,chen2014robust,fazel2013hankel,hua1990matrix,li2024projected,wu2026lifted,wu2026superfast,yang2018sparse}.
These models lead to nonconvex structured low-rank matrix completion problems; see \cite{cai2026spectral} for an overview.

Convex relaxations provide a natural starting point for establishing recovery guarantees.
Representative approaches include total variation norm minimization \cite{candes2014towards}, atomic norm minimization based on positive semidefinite (PSD) Toeplitz matrices \cite{tang2013compressed,chao2017semidefinite}, and nuclear norm minimization based on Hankel matrices \cite{chen2014robust}.
Under suitable conditions, these methods are guaranteed to achieve exact recovery with high probability under random sampling.
However, solving the resulting semidefinite programs is computationally expensive for large-scale problems.

The high computational cost motivates a return to the original nonconvex problems. For low-rank Hankel optimization, fast algorithms include gradient descent based on low-rank factorization \cite{cai2018spectral,li2024projected} and iterative hard thresholding \cite{cai2019fast,wu2026lifted,wu2026superfast}, which exploit low-rank structure for efficient computation.
With spectral initialization, these methods also achieve exact recovery from randomly sampled observations with high probability under suitable conditions.
We note that the low-rank Hankel constraint is a relaxation of $\boldsymbol{x} \in S_0$, since sums of damped complex exponentials also generate low-rank Hankel matrices \cite{yang2024new}.
To better exploit the undamped structure, a low-rank double Hankel model is proposed in \cite{yang2024new}.

To fully exploit the structure of undamped signals, a block matrix composed of Hankel and Toeplitz submatrices has been introduced in \cite{wu2022maximum,cho2016fast,wu2024multichannel}.
Imposing low-rank and PSD constraints on this matrix yields an exact characterization of $S_0$ \cite{wu2022maximum}.
This characterization is based on the classical Carath\'eodory-Fej\'er theorem \cite{caratheodory1911zusammenhang} (see, e.g., \cite{yang2016vandermonde}), which states that a low-rank PSD Toeplitz matrix admits a Vandermonde decomposition with nodes on the unit circle.
Each column of the Vandermonde matrix thus corresponds to a uniformly sampled complex sinusoid.
Furthermore, the PSD constraint on the block matrix ensures that the column space of the signal's Hankel matrix is contained in that of the Toeplitz matrix.
Combined with the Hankel structure, this implies that the signal is a superposition of complex sinusoids.

However, existing algorithms for Hankel-Toeplitz formulations, like ADMM \cite{wu2022maximum} and projected Wirtinger gradient descent (PWGD) \cite{cho2016fast}, remain computationally expensive for large-scaled problems.
This motivates us to develop new formulations and fast algorithms with provable recovery guarantees.

\subsection{Our contributions}
Our main contributions are summarized as follows:
\begin{itemize}
	\item We propose a low-rank factorization formulation of the Hankel-Toeplitz model for spectral super-resolution from partial observations.
	To solve the factorized problem, we develop Hankel-Toeplitz projected gradient descent (HTGD) with a tailored initialization.
	The algorithm exploits the Hankel and Toeplitz structures using the fast Fourier transform (FFT), resulting in a low computational cost per iteration; see Section \ref{sec:prb}.
	\item Under incoherence and suitable sample size conditions, we prove that HTGD converges linearly to the true signal with high probability; see Sections \ref{sec:convergence} and \ref{sec:proof}.
	\item Extensive simulations demonstrate the effectiveness, computational efficiency, and robustness to noise of HTGD through comparisons with existing methods in terms of phase transitions, runtime, and recovery accuracy; see Section \ref{sec:experiments}.
\end{itemize}

Establishing linear convergence of HTGD to the true signal is nontrivial due to the coupled Hankel and Toeplitz structures. Existing low-rank Hankel factorizations, including the asymmetric factorization \cite{cai2018spectral} and the symmetric factorization \cite{li2024projected}, have different factor ambiguities. In contrast, the Hankel-Toeplitz factorization is invariant under real orthogonal transformations, leading us to measure the distance between complex matrix factors using optimal real orthogonal alignment.

Our main technical contribution is to establish positive local curvature of the objective along aligned error directions, by jointly exploiting the Hankel and Toeplitz constraints; see Lemma \ref{lem:curvature}.
Together with sampling estimates in Lemma \ref{lem:tangent_isometry} and Lemma \ref{lem:remainder}, this curvature bound yields a local lower bound on the objective proportional to the squared distance to the true factor; see Lemma \ref{lem:f_Delta}.
Combining this bound with the gradient estimates in Lemma \ref{lem:grad_align} and Lemma \ref{lem:grad_norm}, we prove that each projected gradient step contracts this distance by a fixed factor within a neighborhood of the true factor in Proposition \ref{prop:local}.
We further show that the proposed initialization lies in this neighborhood in Proposition \ref{prop:initialization}.

\subsection{Related work}
This paper extends our conference work \cite{wu2023spectral} by establishing an exact recovery guarantee for HTGD.
We provide a more detailed derivation of the optimization problem and characterize a family of global minimizers.
We also introduce a new initialization procedure, incorporate a projection step, and conduct more extensive numerical experiments.

Wang et al. \cite{wang2025quotient} develop a Riemannian conjugate gradient method on a quotient manifold for the same Hankel-Toeplitz model.
Their convergence analysis shows that every accumulation point of the iterates is a critical point, but does not establish recovery of the true signal.
In contrast, we establish exact recovery with a linear convergence rate under explicit sample size conditions.

\subsection{Notation}
Bold lowercase, bold uppercase, and calligraphic letters denote vectors, matrices, and operators, respectively.
We use $\mathbb{R}$ and $\mathbb{C}$ to denote the sets of real and complex numbers.
For vectors, $\overline{\boldsymbol{x}}$, $\norm{\boldsymbol{x}}_1$, $\norm{\boldsymbol{x}}_2$, and $\diag\sbra{\boldsymbol{x}}$ denote its complex conjugate, $\ell_1$-norm, $\ell_2$-norm, and the diagonal matrix with $\boldsymbol{x}$ on its diagonal, respectively.
For matrices, $\mathrm{Re}\sbra{\boldsymbol{X}}$, $\boldsymbol{X}^T$, $\overline{\boldsymbol{X}}$, $\boldsymbol{X}^H$, $\boldsymbol{X}^{-1}$, $\boldsymbol{X}^\dagger$, $\twon{\boldsymbol{X}}$, $\frobn{\boldsymbol{X}}$, $\rank\sbra{\boldsymbol{X}}$, and $\tr\sbra{\boldsymbol{X}}$ denote its real part, transpose, complex conjugate, conjugate transpose, inverse, pseudoinverse, spectral norm, Frobenius norm, rank, and trace, respectively.
The $\ell_{2,\infty}$-norm is defined as $\norm{\boldsymbol{X}}_{2,\infty} = \max_i \twon{\boldsymbol{X}_{i,:}}$.
For a matrix $\boldsymbol{X}$ of rank $r$, its nonzero singular values are denoted by $\sigma_1(\boldsymbol{X}) \geq \cdots \geq \sigma_r(\boldsymbol{X}) > 0$.
Let $\inp{\boldsymbol{X},\boldsymbol{\Delta}} = \mathrm{Re} \, \tr (\boldsymbol{X}^H \boldsymbol{\Delta})$ denote the real inner product.
We write $\boldsymbol{X} \succeq \boldsymbol{0}$ if $\boldsymbol{X}$ is positive semidefinite (PSD), and use $\boldsymbol{I}$ and $\mathcal{I}$ to denote the identity matrix and identity operator, respectively.
For a linear operator $\mathcal{A}$, $\twon{\mathcal{A}}$ denotes the operator norm induced by the Frobenius norm.
Let $\mathcal{H}\boldsymbol{x}$ and $\mathcal{T}\boldsymbol{t}$ denote the $n\times n$ Hankel and Toeplitz matrices generated by $\boldsymbol{x},\boldsymbol{t}\in\mathbb{C}^{2n-1}$, with adjoint operators $\mathcal{H}^*$ and $\mathcal{T}^*$, respectively.

\section{Problem Formulation and Algorithm} \label{sec:prb}
To recover the true signal $\boldsymbol{x}_\star$ from its observed entries $\mathcal{P}_\Omega(\boldsymbol{x}_\star)$, we consider the following weighted least-squares problem
\equ{
	\min_{\boldsymbol{x}\in\mathbb{C}^N} \inp{\mathcal{P}_\Omega\mathcal{D}(\boldsymbol{x}-\boldsymbol{x}_\star),\mathcal{D}(\boldsymbol{x}-\boldsymbol{x}_\star)}, \quad \st \boldsymbol{x}\in S_0,
	\label{eq:p1}
}
where $\mathcal{D}$ is a diagonal weighting operator to be specified later.
Since $\Omega$ may contain repeated indices and $\mathcal{P}_\Omega$ counts them repeatedly, we use the inner-product form rather than $\twon{\mathcal{P}_\Omega(\boldsymbol{z})}^2$, as the two are not equivalent in this case.
Once the signal is recovered, its frequencies can be obtained by subspace methods \cite{roy1986esprit,hua1990matrix} or Prony's method \cite{prony1795essai}, and its amplitudes by solving a linear least-squares problem.

Without loss of generality, we assume that $N=2n-1$ for integer $n$. If $N=2n-2$, then we may assume that the last entry of a signal of length $N+1$ is not observed. It is shown in \cite[Theorem 1]{wu2022maximum} that, when $r<n$, $S_0$ coincides with the set $S_{\text{HT}}$ of signals admitting the following Hankel-Toeplitz representation:
\equ{
	\begin{split}
		S_{\text{HT}} := \lbra{ \boldsymbol{x}: \,  \begin{bmatrix} \mathcal{T}\overline{\boldsymbol{t}} & \mathcal{H}\overline{\boldsymbol{x}} \\ \mathcal{H}\boldsymbol{x} & \mathcal{T}\boldsymbol{t} \end{bmatrix} \succeq \boldsymbol{0}, \  \rank \begin{bmatrix} \mathcal{T}\overline{\boldsymbol{t}} & \mathcal{H}\overline{\boldsymbol{x}} \\ \mathcal{H}\boldsymbol{x} & \mathcal{T}\boldsymbol{t} \end{bmatrix} \le r \text{ for some } \boldsymbol{t}\in\mathbb{C}^N }
	\end{split}. \nonumber
}
Here, $\mathcal{H}\boldsymbol{x}$ and $\mathcal{T}\boldsymbol{t}$ are $n\times n$ Hankel and Toeplitz matrices, respectively.
Consequently, problem \eqref{eq:p1} is equivalent to the following problem
\equ{
	\min_{\boldsymbol{x}} \inp{\mathcal{P}_{\Omega} \mathcal{D} (\boldsymbol{x}-\boldsymbol{x}_\star), \mathcal{D} (\boldsymbol{x}-\boldsymbol{x}_\star)}, \quad \st \boldsymbol{x} \in S_{\text{HT}}.
	\label{eq:p2}
}

Problem \eqref{eq:p2} can be solved by ADMM \cite{wu2022maximum}.
However, enforcing the rank and PSD constraints in $S_{\text{HT}}$ requires a truncated eigen-decomposition at each iteration, costing $\mathcal{O}(rN^2)$ flops.

\subsection{Hankel-Toeplitz matrix factorization}
To reduce computational cost, we enforce the rank and PSD constraints through the structured factorization
\equs{
	\begin{bmatrix}
		\mathcal{T}\overline{\boldsymbol{t}} & \mathcal{H}\overline{\boldsymbol{x}} \\
		\mathcal{H}\boldsymbol{x} & \mathcal{T}\boldsymbol{t}
	\end{bmatrix}
	= \begin{bmatrix}
		\, \overline{\boldsymbol{Z}} \, \\ \boldsymbol{Z}
	\end{bmatrix}
	\begin{bmatrix}
		\, \overline{\boldsymbol{Z}} \, \\ \boldsymbol{Z}
	\end{bmatrix}^H
	= \begin{bmatrix}
		\overline{\boldsymbol{Z}}\boldsymbol{Z}^T & \overline{\boldsymbol{Z}}\boldsymbol{Z}^H \\
		\boldsymbol{Z}\boldsymbol{Z}^T & \boldsymbol{Z}\boldsymbol{Z}^H
	\end{bmatrix},
}
where the factor $\boldsymbol{Z}\in\mathbb{C}^{n\times r}$.
The resulting signal set is
\equs{
	S_{\text{MF}}
	:= \lbra{
		\boldsymbol{x}:
		\mathcal{H}\boldsymbol{x}
		= \boldsymbol{Z}\boldsymbol{Z}^T,\;
		\mathcal{T}\boldsymbol{t}
		= \boldsymbol{Z}\boldsymbol{Z}^H
		\text{ for some }
		\boldsymbol{t}\in\mathbb{C}^N
		\text{ and }
		\boldsymbol{Z}\in\mathbb{C}^{n\times r}
	}.
}
Our conference paper \cite{wu2023spectral} established the following equivalence.
\begin{theorem}
	\label{thm:t1}
	If $r<n$, then $S_{\mathrm{MF}}=S_{\mathrm{HT}}=S_0$.
\end{theorem}

Define the diagonal weighting operator $\mathcal{D}$ by $[\mathcal{D}\boldsymbol{x}]_j = \sqrt{\omega_j}x_j$ for $0\le j<N$, where $\omega_j$ is the number of entries on the $j$-th anti-diagonal of an $n\times n$ matrix.
For $r<n$, Theorem \ref{thm:t1} gives the following equivalent formulation of \eqref{eq:p2}:
\equ{
		\min_{\boldsymbol{x},\boldsymbol{t},\boldsymbol{Z}}
		\inp{\mathcal{P}_\Omega\mathcal{D}(\boldsymbol{x}-\boldsymbol{x}_\star),
			\mathcal{D}(\boldsymbol{x}-\boldsymbol{x}_\star)},
		\quad \st \mathcal{H}\boldsymbol{x}
		= \boldsymbol{Z}\boldsymbol{Z}^T,
		\quad \mathcal{T}\boldsymbol{t}
		= \boldsymbol{Z}\boldsymbol{Z}^H.
	\label{eq:p3}
}
Since $\mathcal{H}^*\mathcal{H}=\mathcal{T}^*\mathcal{T}=\mathcal{D}^2$, the normalized operators
\equs{
	\mathcal{G}
	:= \mathcal{H}\mathcal{D}^{-1},
	\qquad
	\mathcal{W}
	:= \mathcal{T}\mathcal{D}^{-1}
}
satisfy $\mathcal{G}^*\mathcal{G}=\mathcal{W}^*\mathcal{W}=\mathcal{I}$.
Thus, $\mathcal{G}\mathcal{G}^*$ and $\mathcal{W}\mathcal{W}^*$ are the orthogonal projections onto the Hankel and Toeplitz subspaces, respectively.

Let
\equs{
	\boldsymbol{z}_\star:=\mathcal{D}\boldsymbol{x}_\star.
}
Then $\mathcal{G}\boldsymbol{z}_\star = \mathcal{H} \boldsymbol{x}_\star$.
Applying $\mathcal{G}^*$ and $\mathcal{W}^*$ to the two constraints in \eqref{eq:p3} gives $\mathcal{D}\boldsymbol{x}=\mathcal{G}^*(\boldsymbol{Z}\boldsymbol{Z}^T)$ and $\mathcal{D}\boldsymbol{t}=\mathcal{W}^*(\boldsymbol{Z}\boldsymbol{Z}^H)$.
Substituting them into \eqref{eq:p3} yields the following equivalent problem in $\boldsymbol{Z}$ alone:
\equ{
	\begin{split}
		& \min_{\boldsymbol{Z}}
		\inp{\mathcal{P}_\Omega \mathcal{G}^*(\boldsymbol{Z}\boldsymbol{Z}^T- \mathcal{G} \boldsymbol{z}_\star),
			\mathcal{G}^*(\boldsymbol{Z}\boldsymbol{Z}^T - \mathcal{G} \boldsymbol{z}_\star) } \\
		& \st
		(\mathcal{I}-\mathcal{G}\mathcal{G}^*)(\boldsymbol{Z}\boldsymbol{Z}^T)
		= \boldsymbol{0},
		\quad
		(\mathcal{I}-\mathcal{W}\mathcal{W}^*)(\boldsymbol{Z}\boldsymbol{Z}^H)
		= \boldsymbol{0}.
	\end{split}
	\label{eq:constrained}
}
With the sampling ratio $p:=m/N$, we incorporate the two constraints as quadratic penalties, yielding the following unconstrained problem
\equ{
	\begin{split}
		\min_{\boldsymbol{Z}} f(\boldsymbol{Z})
		& := \frac1{2p}
		\inp{\mathcal{P}_\Omega \mathcal{G}^*(\boldsymbol{Z}\boldsymbol{Z}^T- \mathcal{G} \boldsymbol{z}_\star),
			\mathcal{G}^*(\boldsymbol{Z}\boldsymbol{Z}^T - \mathcal{G} \boldsymbol{z}_\star) } \\
		& \quad + \frac12\frobn{(\mathcal{I}-\mathcal{G}\mathcal{G}^*)(\boldsymbol{Z}\boldsymbol{Z}^T)}^2
		+ \frac12\frobn{(\mathcal{I}-\mathcal{W}\mathcal{W}^*)(\boldsymbol{Z}\boldsymbol{Z}^H)}^2.
	\end{split}
	\label{eq:objective}
}
In the noiseless setting, \eqref{eq:constrained} admits a feasible point with zero loss.
Since every term in $f(\boldsymbol{Z})$ is nonnegative, \eqref{eq:constrained} and \eqref{eq:objective} have the same global minimizers.

\begin{remark}
	By Theorem \ref{thm:t1}, the Hankel-Toeplitz formulation exactly characterizes the undamped signal set $S_0$, whereas the low-rank Hankel formulations \cite{cai2018spectral,li2024projected} relax this model to a larger signal class; see Appendix \ref{append:Hankel}.
	This distinction can improve identifiability from partial observations.
	In Example \ref{ex:toeplitz_identifiability}, the Hankel-Toeplitz formulation \eqref{eq:objective} yields unique recovery of $\boldsymbol{x}_\star$, while the low-rank Hankel formulation \eqref{eq:H} admits both $\boldsymbol{x}_\star$ and infinitely many incorrect reconstructions as global minimizers.
	Thus, attaining the global minimum of \eqref{eq:H} does not guarantee exact signal recovery.
\end{remark}

Let $\boldsymbol{a}(f) := [ 1,e^{-\mathrm{i}2\pi f},\ldots,e^{-\mathrm{i}2\pi f(N-1)} ]^T $ and $\boldsymbol{A}\sbra{\boldsymbol{f}} := \mbra{\boldsymbol{a}(f_1),\ldots,\boldsymbol{a}(f_r)} \in \mathbb{C}^{N\times r}$.
Recall that $\boldsymbol{f}^\star$ and $\boldsymbol{s}^\star$ are the true unknown parameters. Let $\boldsymbol{A}_n(\boldsymbol{f}^\star)\in\mathbb{C}^{n\times r}$ denote the first $n$ rows of $\boldsymbol{A}(\boldsymbol{f}^\star)$, and let $\sqrt{\boldsymbol{s}^\star}$ denote the entrywise principal square root of $\boldsymbol{s}^\star$.
We define the true factor as
\equ{
	\boldsymbol{Z}_\star
	:= \boldsymbol{A}_n(\boldsymbol{f}^\star)\diag ( \sqrt{\boldsymbol{s}^\star} ).
	\label{eq:M}
}
The real orthogonal group is defined by
\equs{
	\mathcal{O}_r := \lbra{\boldsymbol{O}\in\mathbb{R}^{r\times r}:\boldsymbol{O}^T\boldsymbol{O}=\boldsymbol{I}}.
}

\begin{lemma}
	\label{lem:global_minimizers}
	Every matrix in $\lbra{\boldsymbol{Z}_\star\boldsymbol{O}:\boldsymbol{O}\in\mathcal{O}_r}$ is a global minimizer of $f(\boldsymbol{Z})$, with value zero.
\end{lemma}
\begin{proof}
	Since $\boldsymbol{Z}_\star\boldsymbol{Z}_\star^T=\mathcal{G}\boldsymbol{z}_\star$ and $\boldsymbol{Z}_\star\boldsymbol{Z}_\star^H$ is Toeplitz, all three terms in \eqref{eq:objective} vanish at $\boldsymbol{Z}_\star$.
	For any $\boldsymbol{O}\in\mathcal{O}_r$, $\boldsymbol{O}\boldsymbol{O}^T=\boldsymbol{O}\boldsymbol{O}^H=\boldsymbol{I}$ gives $f(\boldsymbol{Z}_\star\boldsymbol{O})=f(\boldsymbol{Z}_\star)=0$.
\end{proof}

\subsection{Hankel-Toeplitz projected gradient descent} \label{sec:alg}
We solve \eqref{eq:objective} using ESPRIT-based initialization followed by projected gradient descent.

\subsubsection{ESPRIT-based Initialization}
\label{sec:ESPRIT_algorithm}
The representation in \eqref{eq:M} suggests constructing the initial factor from estimates of the frequencies and amplitudes. Specifically, we use ESPRIT \cite{roy1986esprit}, a classical subspace-based frequency estimation method, to estimate the frequencies.
We then estimate the amplitudes via least squares and construct the initial factor as follows:
\equ{
	\begin{split}
		\boldsymbol{L}_0
		& = \Gamma_r(p^{-1} \mathcal{H} \mathcal{P}_\Omega(\boldsymbol{x}_\star)), \\
		\boldsymbol{x}_0
		& = \mathcal{D}^{-1}\mathcal{G}^*\boldsymbol{L}_0, \\
		\boldsymbol{f}_0
		& = \operatorname{ESPRIT}(\boldsymbol{L}_0), \\
		\boldsymbol{s}_0
		& = \argmin_{\boldsymbol{s}\in\mathbb{C}^r}
		\twon{\boldsymbol{A}(\boldsymbol{f}_0)\boldsymbol{s}-\boldsymbol{x}_0}^2, \\
		\boldsymbol{Z}_0
		& = \boldsymbol{A}_n(\boldsymbol{f}_0) \, \diag\sbra{\sqrt{\boldsymbol{s}_0}}.
	\end{split}
	\label{eq:init}
}
Here, $\Gamma_r$ denotes a best rank-at-most-$r$ approximation obtained by truncated singular value decomposition (SVD).
Let $\boldsymbol{U}_0 \in\mathbb{C}^{n\times r}$ contain the leading left singular vectors of $\boldsymbol{L}_0$, and let $\boldsymbol{U}_{0,-}$ and $\boldsymbol{U}_{0,+}$ consist of its first and last $n-1$ rows, respectively.
ESPRIT computes the eigenvalues $\lambda_k$ of $\boldsymbol{U}_{0,-}^\dagger\boldsymbol{U}_{0,+}$ and sets $f_{0,k}=-\arg(\lambda_k)/(2\pi)$, where $\arg(\lambda_k)\in(-\pi,\pi]$ denotes the phase of $\lambda_k$.
If $f_{0,k}<0$, we add one so that $f_{0,k}\in[0,1)$.

\subsubsection{Projected gradient descent}
At each iteration, we take a gradient step with stepsize $\eta$ and project onto the convex set $\mathcal{C}$ defined below.
The gradient $\nabla f$ is characterized by
\equs{
	\left.\frac{d}{dt} f(\boldsymbol{Z}+t\boldsymbol{\Delta}) \right|_{t=0}
	= \inp{\nabla f(\boldsymbol{Z}),\boldsymbol{\Delta}},
	\qquad t\in\mathbb{R}.
}
Differentiating \eqref{eq:objective} in any direction $\boldsymbol{\Delta}\in\mathbb{C}^{n\times r}$ gives
\equ{
	\begin{split}
		\inp{\nabla f(\boldsymbol{Z}),\boldsymbol{\Delta}}
		& = \frac1p\inp{\mathcal{P}_\Omega\mathcal{G}^*(\boldsymbol{Z}\boldsymbol{Z}^T-\mathcal{G}\boldsymbol{z}_\star),
			\mathcal{G}^*(\boldsymbol{Z}\boldsymbol{\Delta}^T+\boldsymbol{\Delta}\boldsymbol{Z}^T)} \\
		& \quad + \inp{(\mathcal{I}-\mathcal{G}\mathcal{G}^*)(\boldsymbol{Z}\boldsymbol{Z}^T),
			(\mathcal{I}-\mathcal{G}\mathcal{G}^*)(\boldsymbol{Z}\boldsymbol{\Delta}^T+\boldsymbol{\Delta}\boldsymbol{Z}^T)} \\
		& \quad + \inp{(\mathcal{I}-\mathcal{W}\mathcal{W}^*)(\boldsymbol{Z}\boldsymbol{Z}^H),
			(\mathcal{I}-\mathcal{W}\mathcal{W}^*)(\boldsymbol{Z}\boldsymbol{\Delta}^H+\boldsymbol{\Delta}\boldsymbol{Z}^H)}.
	\end{split}
	\label{eq:directional}
}
Thus, the gradient has two equivalent expressions
\equ{
	\begin{split}
		\nabla f(\boldsymbol{Z})
		& = 2\mbra{
			p^{-1}\mathcal{G}\mathcal{P}_\Omega\mathcal{G}^*(\boldsymbol{Z}\boldsymbol{Z}^T-\mathcal{G}\boldsymbol{z}_\star)
			+(\mathcal{I}-\mathcal{G}\mathcal{G}^*)(\boldsymbol{Z}\boldsymbol{Z}^T)
		}\overline{\boldsymbol{Z}} \\
		& \quad + 2(\mathcal{I}-\mathcal{W}\mathcal{W}^*)(\boldsymbol{Z}\boldsymbol{Z}^H)\boldsymbol{Z} \\
		& = 2\mathcal{G}\mbra{
			p^{-1}\mathcal{P}_\Omega\sbra{\mathcal{G}^*(\boldsymbol{Z}\boldsymbol{Z}^T)-\boldsymbol{z}_\star}
			-\mathcal{G}^*(\boldsymbol{Z}\boldsymbol{Z}^T)
		}\overline{\boldsymbol{Z}} \\
		& \quad - 2\mathcal{W}\mathcal{W}^*(\boldsymbol{Z}\boldsymbol{Z}^H)\boldsymbol{Z}
		+ 2\boldsymbol{Z}\sbra{\boldsymbol{Z}^T\overline{\boldsymbol{Z}}+\boldsymbol{Z}^H\boldsymbol{Z}}.
	\end{split}
	\label{eq:gradient}
}

The true factor $\boldsymbol{Z}_\star$ has equal row norms, since $\| \boldsymbol{e}_j^T\boldsymbol{Z}_\star \|^2_2 = \sum_{k=1}^r\abs{s_k}=\frobn{\boldsymbol{Z}_\star}^2/n$ for $0\le j<n$.
To control the row norms of the iterates without knowing $\frobn{\boldsymbol{Z}_\star}$, we use the initial factor $\boldsymbol{Z}_0$ to define the closed convex set
\equ{
	\mathcal{C}
	:= \lbra{
		\boldsymbol{Z}\in\mathbb{C}^{n\times r}:
		\twoinfn{\boldsymbol{Z}}
		\le \frac{2\frobn{\boldsymbol{Z}_0}}{\sqrt n}
	}.
	\label{eq:row_constraint}
}
The Frobenius projection onto $\mathcal{C}$ rescales each row whose norm exceeds this bound:
\equs{
	\sbra{\mathcal{P}_{\mathcal{C}}(\boldsymbol{Z})}_{i,:}
	=
	\begin{cases}
		\boldsymbol{Z}_{i,:},
		& \text{if } \twon{\boldsymbol{Z}_{i,:}}
		\le \dfrac{2\frobn{\boldsymbol{Z}_0}}{\sqrt n}, \\
		\frac{\boldsymbol{Z}_{i,:}}{\norm{\boldsymbol{Z}_{i,:}}_2} \frac{2\frobn{\boldsymbol{Z}_0}}{\sqrt n},
		& \text{otherwise}.
	\end{cases}
}
The row norm bound is used in the convergence analysis. Obviously, $\boldsymbol{Z}_0\in\mathcal{C}$.
The complete algorithm is summarized in Algorithm \ref{alg:HTGD}.
\begin{algorithm}[ht]
	\caption{Hankel-Toeplitz projected gradient descent (HTGD)}
	\label{alg:HTGD}
	\noindent\textbf{Input:} Observations $\mathcal{P}_\Omega(\boldsymbol{x}_\star)$, number of frequencies $r$\par
    \noindent Initialize $\boldsymbol{Z}_0$ by \eqref{eq:init}\par
    \noindent\textbf{for} $t=0,1,\ldots$ \textbf{do}\par
    \noindent\hspace*{1.5em}$\boldsymbol{Z}_{t+1}=\mathcal{P}_{\mathcal{C}}(\boldsymbol{Z}_t-\eta\nabla f(\boldsymbol{Z}_t))$\par
    \noindent\textbf{end for}\par
    \noindent\textbf{Output:} $\boldsymbol{z}_t=\mathcal{G}^*(\boldsymbol{Z}_t\boldsymbol{Z}_t^T)$ and $\boldsymbol{x}_t=\mathcal{D}^{-1}\boldsymbol{z}_t$
\end{algorithm}

\subsubsection{Computational complexity}
We analyze the cost of each iteration using the second expression in \eqref{eq:gradient}.
For $\boldsymbol{v}\in\mathbb{C}^N$ and $\boldsymbol{Z}\in\mathbb{C}^{n\times r}$, the main operations have the following costs:
\begin{itemize}
	\item The Hankel operations $(\mathcal{G}\boldsymbol{v})\boldsymbol{Z}$ and $\mathcal{G}^*(\boldsymbol{Z}\boldsymbol{Z}^T)$ can be evaluated using FFT-based convolutions and diagonal scaling \cite{lu2015fast,cai2019fast}.
	Each operation requires $\mathcal{O}(rN\log N)$ flops.

	\item The Toeplitz operations $(\mathcal{W}\boldsymbol{v})\boldsymbol{Z}$ and $\mathcal{W}^*(\boldsymbol{Z}\boldsymbol{Z}^H)$ have analogous FFT-based implementations with the same complexity.

	\item Forming the $r\times r$ matrices $\boldsymbol{Z}^T\overline{\boldsymbol{Z}}$ and $\boldsymbol{Z}^H\boldsymbol{Z}$ and evaluating $\boldsymbol{Z} ( \boldsymbol{Z}^T\overline{\boldsymbol{Z}}+\boldsymbol{Z}^H\boldsymbol{Z} )$ requires $\mathcal{O}(r^2N)$ flops.
\end{itemize}
The gradient update and projection onto $\mathcal{C}$ require an additional $\mathcal{O}(rN)$ flops.
Thus, each HTGD iteration costs $\mathcal{O}(rN\log N+r^2N)$ flops. For $r\ll N$, this is substantially lower than the $\mathcal{O}(rN^2)$ per-iteration cost of ADMM \cite{wu2022maximum} and PWGD \cite{cho2016fast}.

\section{Theoretical Guarantee} \label{sec:convergence}
Throughout this paper, we assume $1\le r<n$, the true frequencies $\{ f_k^\star \}$ are distinct, and every amplitude $s_k^\star$ is nonzero.
Then $\boldsymbol{Z}_\star$ has full column rank and $\mathcal{G}\boldsymbol{z}_\star$ has rank $r$.

We measure the complex factor error after optimal real orthogonal alignment by
\equ{
	\dist(\boldsymbol{Z},\boldsymbol{Z}_\star)
	:=\min_{\boldsymbol{O}\in\mathcal{O}_r}\frobn{\boldsymbol{Z}-\boldsymbol{Z}_\star\boldsymbol{O}}. \label{eq:dist}
}

\begin{lemma} \label{lem:SVD_alignment}
	Suppose $
	\operatorname{Re}(\boldsymbol{Z}_\star^H\boldsymbol{Z})
	=\boldsymbol{O}_1\boldsymbol{\Lambda}\boldsymbol{O}_2^T$
	is a full real SVD.
	Then $\boldsymbol{O}=\boldsymbol{O}_1\boldsymbol{O}_2^T$ attains the minimum in \eqref{eq:dist}.
	Moreover, $\operatorname{Re}\sbra{(\boldsymbol{Z}_\star\boldsymbol{O})^H(\boldsymbol{Z}-\boldsymbol{Z}_\star\boldsymbol{O})
	}$ is symmetric.
\end{lemma}

\begin{proof}
	The proof is deferred to Appendix \ref{append:SVD_alignment}.
\end{proof}

\subsection{Positive local curvature}
We begin the convergence analysis of HTGD by establishing positive curvature of $f(\boldsymbol{Z})$ at $\boldsymbol{Z}_\star$ along optimally aligned error directions $\boldsymbol{\Delta}$.

For a given $\boldsymbol{Z}$, let $\boldsymbol{O}$ attain the minimum in \eqref{eq:dist}.
Throughout this subsection, we denote the aligned factor $\boldsymbol{Z}_\star\boldsymbol{O}$ by $\boldsymbol{Z}_\star$.
The corresponding optimally aligned error direction is
\equs{
	\boldsymbol{\Delta}
	:= \boldsymbol{Z}-\boldsymbol{Z}_\star.
}
Then $\frobn{\boldsymbol{\Delta}}=\dist(\boldsymbol{Z},\boldsymbol{Z}_\star)$, and Lemma \ref{lem:SVD_alignment} implies $\boldsymbol{\Delta}\in\mathcal{D}_\star$, where
\equs{
	\mathcal{D}_\star
	:= \lbra{
		\boldsymbol{\Delta}\in\mathbb{C}^{n\times r}:
		\operatorname{Re}(\boldsymbol{Z}_\star^H\boldsymbol{\Delta})
		\text{ is symmetric}
	}.
}

Since $f(\boldsymbol{Z}_\star)=0$ and $\nabla f(\boldsymbol{Z}_\star)=\boldsymbol{0}$, a Taylor expansion of $f(\boldsymbol{Z})$ around $\boldsymbol{Z}_\star$ gives
\equs{
	f(\boldsymbol{Z})
	= \frac12
	\inp{\boldsymbol{\Delta},\nabla^2 f(\boldsymbol{Z}_\star)[\boldsymbol{\Delta}]}
	+ O(\frobn{\boldsymbol{\Delta}}^3),
	\qquad
	\text{as } \frobn{\boldsymbol{\Delta}}\to 0,
}
where $\nabla^2 f(\boldsymbol{Z}_\star)$ denotes the Hessian.
For any $\boldsymbol{\Delta}\in\mathcal{D}_\star$, we have
\equs{
	\begin{split}
		\inp{\boldsymbol{\Delta},\nabla^2 f(\boldsymbol{Z}_\star)[\boldsymbol{\Delta}]}
		& = \left.\frac{d}{dt}
		\inp{\nabla f(\boldsymbol{Z}_\star+t\boldsymbol{\Delta}),\boldsymbol{\Delta}}
		\right|_{t=0} \\
		& = \frac1p\inp{
			\mathcal{P}_\Omega\mathcal{G}^*(\boldsymbol{Z}_\star\boldsymbol{\Delta}^T+\boldsymbol{\Delta}\boldsymbol{Z}_\star^T),
			\mathcal{G}^*(\boldsymbol{Z}_\star\boldsymbol{\Delta}^T+\boldsymbol{\Delta}\boldsymbol{Z}_\star^T)
		} \\
		& \quad+\frobn{
			(\mathcal{I}-\mathcal{G}\mathcal{G}^*)(\boldsymbol{Z}_\star\boldsymbol{\Delta}^T+\boldsymbol{\Delta}\boldsymbol{Z}_\star^T)
		}^2 \\
		& \quad+\frobn{
			(\mathcal{I}-\mathcal{W}\mathcal{W}^*)(\boldsymbol{Z}_\star\boldsymbol{\Delta}^H+\boldsymbol{\Delta}\boldsymbol{Z}_\star^H)
		}^2 \\
		& \ge \frac12\mbra{
			\frobn{\boldsymbol{Z}_\star\boldsymbol{\Delta}^T+\boldsymbol{\Delta}\boldsymbol{Z}_\star^T}^2
			+ \frobn{
				(\mathcal{I}-\mathcal{W}\mathcal{W}^*)(\boldsymbol{Z}_\star\boldsymbol{\Delta}^H+\boldsymbol{\Delta}\boldsymbol{Z}_\star^H)
			}^2
		}.
	\end{split}
}
Here, the second equality follows from \eqref{eq:directional} and the vanishing residuals at $\boldsymbol{Z}_\star$.
The inequality holds on the sampling event in Lemma \ref{lem:tangent_isometry}.

This lower bound motivates the definition of the curvature parameter
\equ{
	\alpha_\star
	:= \min_{\substack{\boldsymbol{\Delta}\in\mathcal{D}_\star \\ \frobn{\boldsymbol{\Delta}}=1}}
	\mbra{
		\frobn{\boldsymbol{Z}_\star\boldsymbol{\Delta}^T+\boldsymbol{\Delta}\boldsymbol{Z}_\star^T}^2
		+ \frobn{
			(\mathcal{I}-\mathcal{W}\mathcal{W}^*)(\boldsymbol{Z}_\star\boldsymbol{\Delta}^H+\boldsymbol{\Delta}\boldsymbol{Z}_\star^H)
		}^2
	}.
	\label{eq:alpha}
}
On the same event, it follows that
\equs{
	\inp{\boldsymbol{\Delta},\nabla^2 f(\boldsymbol{Z}_\star)[\boldsymbol{\Delta}]}
	\ge \frac{\alpha_\star}{2}\frobn{\boldsymbol{\Delta}}^2,
	\qquad
	\boldsymbol{\Delta}\in\mathcal{D}_\star.
}

To establish positive local curvature, it remains to show that $\alpha_\star>0$.
This is guaranteed by the following lemma.

\begin{lemma}
	\label{lem:curvature}
	The curvature parameter $\alpha_\star$ defined in \eqref{eq:alpha} satisfies
	\equs{
		0
		< \alpha_\star
		\le 8\twon{\boldsymbol{Z}_\star}^2.
	}
\end{lemma}

\begin{proof}
	The proof is deferred to Appendix \ref{append:kernel}.
\end{proof}

\subsection{Sampling and incoherence assumptions}
For ease of analysis, we consider sampling with replacement, as in \cite{chen2014robust,cai2018spectral,cai2019fast}.
Let $\Omega :=\{a_k\}_{k=1}^m$ be a multiset of indices sampled independently and uniformly from $\{0,\ldots,N-1\}$.

Low rank restricts the number of nonzero singular values but does not prevent the associated singular vectors from being concentrated on a few coordinates.
For example, a rank-one matrix supported on a single entry cannot be recovered if that entry is unobserved.
The incoherence assumption controls this concentration by bounding the row norms of the left and right singular vectors \cite{candes2012exact}.
For the Hankel matrix of a spectrally sparse signal, the Vandermonde decomposition characterizes the singular subspaces and motivates the incoherence condition in Definition \ref{def:mu_incoherence} \cite{chen2014robust,cai2019fast,cai2018spectral}.
The last two inequalities in \eqref{eq:row_incoherence} relate this condition to the standard incoherence bounds on singular vectors.

\begin{definition}
	\label{def:mu_incoherence}
	Recall that $\mathcal{G}\boldsymbol{z}_\star = \boldsymbol{A}_n(\boldsymbol{f}^\star)\diag{\sbra{\boldsymbol{s}^\star}}\boldsymbol{A}_n^T(\boldsymbol{f}^\star)$ is the rank-$r$ Hankel matrix associated with the true signal.
	For $\mu\ge1$, we say that $\mathcal{G}\boldsymbol{z}_\star$ is $\mu$-incoherent if
	\equs{
		\sigma_r\sbra{\boldsymbol{A}_n^H(\boldsymbol{f}^\star)\boldsymbol{A}_n(\boldsymbol{f}^\star)}
		\ge \frac{n}{\mu}.
	}
	Here, $\sigma_r(\cdot)$ denotes the $r$-th largest singular value.
\end{definition}
It is shown in \cite[Theorem 2]{liao2016music} that $\mu$-incoherence holds provided that the minimum wrap-around separation between frequencies is greater than a value of approximately $2/N$.

\subsection{Exact recovery}
For simplicity, we write
\equs{
	\sigma_1:=\sigma_1(\mathcal{G}\boldsymbol{z}_\star),\qquad
	\sigma_r:=\sigma_r(\mathcal{G}\boldsymbol{z}_\star),\qquad
	\kappa:= \sigma_1 / \sigma_r.
}
Under the sampling model and incoherence condition, we establish the following recovery guarantee for HTGD.

\begin{theorem} \label{thm:main}
	Assume $\mathcal{G}\boldsymbol{z}_\star$ is $\mu$-incoherent and $0<\eta\le 1/(128\frobn{\boldsymbol{Z}_0}^2)$.
	There exist a universal constant $C>0$ and an initialization constant $\rho\in(0,1]$ depending only on $\boldsymbol{z}_\star$ such that, if
	\equ{
		m
		\ge C\mu r^2\kappa^2
		\max\lbra{ \mu\sigma_r^2 \alpha_\star^{-2},\rho^{-2}}
		\log n,
		\label{eq:samples}
	}
	then, with probability at least $1-n^{-2}$, every iterate of Algorithm \ref{alg:HTGD} satisfies
	\equ{
		\dist^2(\boldsymbol{Z}_t,\boldsymbol{Z}_\star)
		\le\sbra{1-\frac{\eta\alpha_\star}{4}}^t
		\dist^2(\boldsymbol{Z}_0,\boldsymbol{Z}_\star),
		\qquad t\ge0.
		\label{eq:linear}
	}
	Moreover, the signal estimates $\boldsymbol{x}_t=\mathcal{D}^{-1}\mathcal{G}^*(\boldsymbol{Z}_t\boldsymbol{Z}_t^T)$ converge linearly to $\boldsymbol{x}_\star$.
\end{theorem}
\begin{proof}
	The proof is deferred to Section \ref{sec:proof}.
\end{proof}

To the best of our knowledge, Theorem \ref{thm:main} gives the first exact recovery and linear convergence guarantee for a nonconvex algorithm based on the Hankel-Toeplitz model.

The sample bound in \eqref{eq:samples} depends on the curvature parameter $\alpha_\star$ and the initialization constant $\rho$.
For a fixed admissible stepsize, a larger $\alpha_\star$ gives faster convergence and reduces the corresponding term in the sample bound.
The term involving $\rho^{-2}$ accounts for the samples needed to obtain an initial factor $\boldsymbol{Z}_0$ within the convergence neighborhood.
If $\alpha_\star/\sigma_r$ and $\rho$ are bounded below by positive absolute constants, \eqref{eq:samples} gives the same $\mathcal{O}(\mu^2r^2\kappa^2\log n)$ sufficient sample order as Hankel PGD \cite{cai2018spectral}.

\section{Proof of Theorem \ref{thm:main}}
\label{sec:proof}
The proof combines the initialization estimate in Proposition \ref{prop:initialization} with the local contraction in Proposition \ref{prop:local}.

\subsection{Initialization}
\label{sec:initialization_proof}

\begin{proposition}
	\label{prop:initialization}
	Assume $\mathcal{G}\boldsymbol{z}_\star$ is $\mu$-incoherent.
	There exist a universal constant $C>0$ and a constant $\rho\in(0,1]$ depending only on $\boldsymbol{z}_\star$ such that, if $$m\ge C\mu r^2\kappa^2\rho^{-2}\log n,$$
	then, with probability at least $1-\frac13 n^{-2}$, the initialization in Algorithm \ref{alg:HTGD} satisfies
	\equ{
		\dist(\boldsymbol{Z}_0,\boldsymbol{Z}_\star)
		\le\frac{\sqrt{\alpha_\star}}{16}. \label{eq:Z0}
	}
\end{proposition}

\begin{proof}
	The proof is deferred to Appendix \ref{append:ESPRIT}.
\end{proof}

\subsection{Local contraction}
\label{sec:local_proof}

\begin{proposition}
	\label{prop:local}
	Assume $\mathcal{G}\boldsymbol{z}_\star$ is $\mu$-incoherent and
	\equs{
		m
		\ge C\mu^2r^2\kappa^2\sigma_r^2\alpha_\star^{-2}\log n
	}
	for a sufficiently large universal constant $C>0$.
	Then there exists a sampling event of probability at least $1-\frac23 n^{-2}$ on which the following statement holds.
	If \eqref{eq:Z0} holds and the stepsize satisfies $0<\eta\le1/(128\frobn{\boldsymbol{Z}_0}^2)$, then the iterates of Algorithm \ref{alg:HTGD} satisfy
	\equs{
		\dist^2(\boldsymbol{Z}_{t+1},\boldsymbol{Z}_\star)
		\le\sbra{1-\frac{\eta\alpha_\star}{4}}
		\dist^2(\boldsymbol{Z}_t,\boldsymbol{Z}_\star)
	}
	simultaneously for all $t\ge0$ such that $\dist(\boldsymbol{Z}_t,\boldsymbol{Z}_\star)\le\sqrt{\alpha_\star}/16$.
\end{proposition}

We prove Proposition \ref{prop:local} using the following uniform sampling estimates and local bounds on the objective and gradient.

\subsubsection{Sampling estimates} \label{sec:HankelRIP}
We denote by
\equs{
	T_\star
	:=\lbra{\boldsymbol{Z}_\star\boldsymbol{D}^T+\boldsymbol{E}\boldsymbol{Z}_\star^T: \boldsymbol{D},\boldsymbol{E}\in\mathbb{C}^{n\times r}}
}
the tangent space of the rank-$r$ matrix manifold at $\boldsymbol{Z}_\star\boldsymbol{Z}_\star^T$.

\begin{lemma}
	\label{lem:tangent_isometry}
	Assume $\mathcal{G}\boldsymbol{z}_\star$ is $\mu $-incoherent and $m\ge C\mu r\log n$ for a universal constant $C>0$. Then, with probability at least $1-\frac13 n^{-2}$,
	\equs{
		\frac12\frobn{\boldsymbol{X}}^2
		\le\frac1p\inp{\mathcal{P}_\Omega\mathcal{G}^* \boldsymbol{X} ,\mathcal{G}^*\boldsymbol{X}}
		+\frobn{(\mathcal{I}-\mathcal{G}\mathcal{G}^*)\boldsymbol{X}}^2
		\le\frac32\frobn{\boldsymbol{X}}^2,\qquad \boldsymbol{X}\in T_\star.
	}
\end{lemma}

\begin{proof}
The proof is deferred to Appendix \ref{append:tangent_isometry}.
\end{proof}

\begin{lemma}
	\label{lem:remainder}
	Assume $\mathcal{G}\boldsymbol{z}_\star$ is $\mu$-incoherent and $m \ge C\mu^2r^2\kappa^2\sigma_r^2\alpha_\star^{-2}\log n$
	for a sufficiently large universal constant $C>0$.
	Then there exists a sampling event of probability at least $1-\frac13 n^{-2}$ on which the following statement holds.
	If \eqref{eq:Z0} holds, then
	\equs{
		\begin{split}
			\frac1p
			\inp{
				\mathcal{P}_\Omega\mathcal{G}^*(\boldsymbol{\Delta}\boldsymbol{\Delta}^T),
				\mathcal{G}^*(\boldsymbol{\Delta}\boldsymbol{\Delta}^T)
			}
			& +\frobn{
				(\mathcal{I}-\mathcal{G}\mathcal{G}^*)(\boldsymbol{\Delta}\boldsymbol{\Delta}^T)
			}^2 \\
			& +\frobn{
				(\mathcal{I}-\mathcal{W}\mathcal{W}^*)(\boldsymbol{\Delta}\boldsymbol{\Delta}^H)
			}^2
			\le \frac{\alpha_\star}{64}\frobn{\boldsymbol{\Delta}}^2
		\end{split}
	}
	simultaneously for all $\boldsymbol{Z}\in\mathcal{C}$ satisfying $\dist(\boldsymbol{Z},\boldsymbol{Z}_\star)\le\sqrt{\alpha_\star}/16$.
	Here, $\boldsymbol{\Delta}=\boldsymbol{Z}-\boldsymbol{Z}_\star\boldsymbol{O}$, where $\boldsymbol{O}$ is any optimal real orthogonal alignment between $\boldsymbol{Z}$ and $\boldsymbol{Z}_\star$.
\end{lemma}

\begin{proof}
	The proof is deferred to Appendix \ref{append:remainder}.
\end{proof}

\subsubsection{Local objective and gradient bounds}
Assume that the incoherence and sample size conditions in Lemmas \ref{lem:tangent_isometry} and \ref{lem:remainder} hold.
For the next two lemmas, work on the intersection of the sampling events in these two lemmas, which has probability at least $1-\frac23 n^{-2}$.
On this event, assume additionally that \eqref{eq:Z0} holds.

\begin{lemma} \label{lem:f_Delta}
If $\boldsymbol{Z}\in\mathcal{C}$ and $\dist(\boldsymbol{Z},\boldsymbol{Z}_\star)\le\sqrt{\alpha_\star}/16$, then
\equs{
	\frac{\alpha_\star}{8} \dist^2(\boldsymbol{Z},\boldsymbol{Z}_\star)
	\le f(\boldsymbol{Z})
	\le 8\twon{\boldsymbol{Z}_\star}^2 \dist^2(\boldsymbol{Z},\boldsymbol{Z}_\star).
}
\end{lemma}
\begin{proof}
	The proof is deferred to Appendix \ref{append:f_Delta}.
\end{proof}

\begin{lemma} \label{lem:grad_align}
	Let $\boldsymbol{O}$ be an optimal real orthogonal alignment between $\boldsymbol{Z}$ and $\boldsymbol{Z}_\star$.
	If $\boldsymbol{Z}\in\mathcal{C}$ and $\dist(\boldsymbol{Z},\boldsymbol{Z}_\star)\le\sqrt{\alpha_\star}/16$, then
	\equs{
		\inp{\nabla f(\boldsymbol{Z}),\boldsymbol{Z}-\boldsymbol{Z}_\star\boldsymbol{O}}
		\ge \frac32 f(\boldsymbol{Z}).
	}
\end{lemma}
\begin{proof}
	The proof is deferred to Appendix \ref{append:grad_align}.
\end{proof}

\begin{lemma} \label{lem:grad_norm}
	For every $\boldsymbol{Z}\in\mathcal{C}$, we have
	\equs{
		\frobn{\nabla f(\boldsymbol{Z})}^2
		\le128\frobn{\boldsymbol{Z}_0}^2 f(\boldsymbol{Z}).
	}
\end{lemma}
\begin{proof}
	The proof is deferred to Appendix \ref{append:grad_norm}.
\end{proof}

\subsubsection{Proof of Proposition \ref{prop:local}}
\label{sec:proof_Prop1}
Let $\boldsymbol{O}_t$ be an optimal real orthogonal alignment between $\boldsymbol{Z}_t$ and $\boldsymbol{Z}_\star$.
We have
\equs{
	\begin{split}
		\dist^2(\boldsymbol{Z}_{t+1},\boldsymbol{Z}_\star)
		& = \frobn{ \boldsymbol{Z}_{t+1} - \boldsymbol{Z}_\star \boldsymbol{O}_{t+1} }^2 \\
		& \le \frobn{\mathcal{P}_{\mathcal{C}}(\boldsymbol{Z}_t-\eta\nabla f(\boldsymbol{Z}_t))-\boldsymbol{Z}_\star\boldsymbol{O}_t}^2\\
		& \le\frobn{\boldsymbol{Z}_t-\eta\nabla f(\boldsymbol{Z}_t)-\boldsymbol{Z}_\star\boldsymbol{O}_t}^2\\
		& =\dist^2(\boldsymbol{Z}_t,\boldsymbol{Z}_\star)
		-2\eta\inp{\nabla f(\boldsymbol{Z}_t),\boldsymbol{Z}_t-\boldsymbol{Z}_\star\boldsymbol{O}_t}
		+\eta^2\frobn{\nabla f(\boldsymbol{Z}_t)}^2\\
		& \le\dist^2(\boldsymbol{Z}_t,\boldsymbol{Z}_\star)
		-\sbra{3\eta-128\eta^2\frobn{\boldsymbol{Z}_0}^2}f(\boldsymbol{Z}_t)\\
		& \le\dist^2(\boldsymbol{Z}_t,\boldsymbol{Z}_\star)-2\eta f(\boldsymbol{Z}_t)\\
		& \le\sbra{1-\frac{\eta\alpha_\star}{4}}\dist^2(\boldsymbol{Z}_t,\boldsymbol{Z}_\star).
	\end{split}
}
Here, the first inequality follows from the optimality of $\boldsymbol{O}_{t+1}$, the second uses the nonexpansiveness of projection and $\boldsymbol{Z}_\star\boldsymbol{O}_t\in\mathcal{C}$, the third uses Lemma \ref{lem:grad_align} and Lemma \ref{lem:grad_norm}, the fourth uses the stepsize condition, and the fifth uses Lemma \ref{lem:f_Delta}.

It remains to verify that $\boldsymbol{Z}_\star\boldsymbol{O}_t\in\mathcal{C}$ and that the assumed sample size meets the condition of Lemma \ref{lem:tangent_isometry}, which is used in proving Lemmas \ref{lem:f_Delta} and \ref{lem:grad_align}.

First, \eqref{eq:Z0} and Lemma \ref{lem:curvature} give
\equ{
	\dist(\boldsymbol{Z}_0,\boldsymbol{Z}_\star)
	\le \frac{\sqrt{\alpha_\star}}{16}
	\le \frac{\sqrt{8}}{16}\twon{\boldsymbol{Z}_\star}
	\le \frac14\frobn{\boldsymbol{Z}_\star}.  \label{eq:dist_upper}
}
Together with $\dist(\boldsymbol{Z}_0,\boldsymbol{Z}_\star) \ge \frobn{\boldsymbol{Z}_\star} - \frobn{\boldsymbol{Z}_0}$, this implies
\equ{
	\frobn{\boldsymbol{Z}_\star} \le \frac{4}{3} \frobn{\boldsymbol{Z}_0}. \label{eq:ZZ0}
}
Since $\boldsymbol{O}_t$ preserves row norms and $\boldsymbol{Z}_\star$ has equal row norms, we obtain
\equs{
	\twoinfn{\boldsymbol{Z}_\star\boldsymbol{O}_t}
	= \twoinfn{\boldsymbol{Z}_\star}
	= \frac{\frobn{\boldsymbol{Z}_\star}}{\sqrt n}
	\le \frac{4\frobn{\boldsymbol{Z}_0}}{3\sqrt n}
	\le \frac{2\frobn{\boldsymbol{Z}_0}}{\sqrt n},
}
which proves $\boldsymbol{Z}_\star\boldsymbol{O}_t\in\mathcal{C}$.

Second, take the unit direction $\boldsymbol{\Delta}=\boldsymbol{Z}_\star/\frobn{\boldsymbol{Z}_\star}\in\mathcal{D}_\star$.
Then $\boldsymbol{Z}_\star\boldsymbol{\Delta}^H+\boldsymbol{\Delta}\boldsymbol{Z}_\star^H$ is Toeplitz.
It follows from \eqref{eq:alpha} that
\equs{
		\alpha_\star
		\le \frac{4\frobn{\boldsymbol{Z}_\star\boldsymbol{Z}_\star^T}^2}{\frobn{\boldsymbol{Z}_\star}^2}\\
		= \frac{4\tr{\sbra{\boldsymbol{Z}_\star^H(\boldsymbol{Z}_\star\boldsymbol{Z}_\star^T)\overline{\boldsymbol{Z}_\star}}}}{\frobn{\boldsymbol{Z}_\star}^2}
		\le \frac{4\frobn{\boldsymbol{Z}_\star}\twon{\boldsymbol{Z}_\star\boldsymbol{Z}_\star^T}\frobn{\overline{\boldsymbol{Z}_\star}}}{\frobn{\boldsymbol{Z}_\star}^2}
		= 4\sigma_1.
}
Since $\kappa\sigma_r=\sigma_1$ and $\mu r\ge1$, we have $\mu^2r^2\kappa^2\sigma_r^2\alpha_\star^{-2}\ge\mu^2r^2/16\ge\mu r/16$.
Hence the assumed sample size also satisfies the condition of Lemma \ref{lem:tangent_isometry} after increasing the universal constant.

\subsection{Proof of Theorem \ref{thm:main}}
Choose $\rho$ as in Proposition \ref{prop:initialization} and take the universal constant in \eqref{eq:samples} sufficiently large for both Propositions \ref{prop:initialization} and \ref{prop:local}.
By a union bound, with probability at least $1-\frac13 n^{-2}-\frac23 n^{-2}=1-n^{-2}$, \eqref{eq:Z0} holds and the contraction in Proposition \ref{prop:local} applies at every iteration satisfying its distance condition.
We work on this event.

It follows from  the stepsize condition, Lemma \ref{lem:curvature}, and \eqref{eq:ZZ0} that
\equs{
	0
	<\frac{\eta\alpha_\star}{4}
	\le\frac{\twon{\boldsymbol{Z}_\star}^2}{64\frobn{\boldsymbol{Z}_0}^2}
	\le\frac1{36}.
}
Thus the contraction factor lies in $(0,1)$.
Starting from \eqref{eq:Z0}, the contraction in Proposition \ref{prop:local} preserves the bound $\dist(\boldsymbol{Z}_t,\boldsymbol{Z}_\star)\le\sqrt{\alpha_\star}/16$ at every iteration.
Induction therefore proves \eqref{eq:linear} for all $t\ge0$ on the same event.

For the signal estimates, we have
\equs{
	\begin{split}
		\twon{\boldsymbol{x}_t-\boldsymbol{x}_\star}
		& \le \twon{\boldsymbol{z}_t-\boldsymbol{z}_\star}\\
		& =\twon{\mathcal{G}^*(\boldsymbol{Z}_t\boldsymbol{Z}_t^T-\boldsymbol{Z}_\star\boldsymbol{Z}_\star^T)}\\
		& \le\frobn{\boldsymbol{Z}_t\boldsymbol{Z}_t^T-\boldsymbol{Z}_\star\boldsymbol{Z}_\star^T}\\
		& \le\sbra{\twon{\boldsymbol{Z}_t}+\twon{\boldsymbol{Z}_\star}}\dist(\boldsymbol{Z}_t,\boldsymbol{Z}_\star)\\
		& \le\frac94\twon{\boldsymbol{Z}_\star}
		\sbra{1-\frac{\eta\alpha_\star}{4}}^{t/2}\dist(\boldsymbol{Z}_0,\boldsymbol{Z}_\star).
	\end{split}
}
Here, the first inequality uses $\boldsymbol{x}_t = \mathcal{D}^{-1} \boldsymbol{z}_t$, $\boldsymbol{x}_\star = \mathcal{D}^{-1} \boldsymbol{z}_\star$, and $\twon{\mathcal{D}^{-1}}\le1$, and the last uses \eqref{eq:linear} and
\equs{
	\twon{\boldsymbol{Z}_t}
	\le\twon{\boldsymbol{Z}_\star}+\dist(\boldsymbol{Z}_t,\boldsymbol{Z}_\star)
	\le\twon{\boldsymbol{Z}_\star}+\frac{\sqrt{\alpha_\star}}{16}
	\le\frac54\twon{\boldsymbol{Z}_\star},
}
where the last inequality follows from Lemma \ref{lem:curvature}.
This proves the linear convergence of $\boldsymbol{x}_t$ to $\boldsymbol{x}_\star$.

\section{Numerical Experiments}
\label{sec:experiments}
In this section, we evaluate the performance of HTGD through comparisons with representative methods for spectral super-resolution.
Atomic norm minimization (ANM) \cite{tang2013compressed} and enhanced matrix completion (EMaC) \cite{chen2014robust} serve as convex baselines based on the Toeplitz matrix and the Hankel matrix, respectively.
Projected gradient descent (PGD) \cite{cai2018spectral} and symmetric Hankel projected gradient descent (SHGD) \cite{li2024projected} provide nonconvex baselines based on asymmetric and symmetric low-rank Hankel factorizations, respectively.
We also include projected Wirtinger gradient descent (PWGD) \cite{cho2016fast}, which performs truncated eigen-decomposition directly on the Hankel-Toeplitz matrix in each iteration.

The source code for HTGD in MATLAB is publicly available at
\begin{center}
	\vspace{0.5em}
	\url{https://github.com/wxm25/HTGD}.
	\vspace{0.5em}
\end{center}
In the implementation of HTGD, to accelerate convergence, we select the stepsize using an Armijo backtracking line search.
At each iteration $t$, we test $\eta=2^{-k}$, $k=0,\ldots,20$, in this order and accept the first value satisfying
\equs{
	f(\boldsymbol{Z}_t-\eta\nabla f(\boldsymbol{Z}_t))
	\le f(\boldsymbol{Z}_t)-0.2\eta\frobn{\nabla f(\boldsymbol{Z}_t)}^2.
}
The accepted stepsize is then used in the update.
If no candidate is accepted, HTGD terminates and returns the current estimate.
HTGD also terminates when $\twon{\boldsymbol{x}_{t+1}-\boldsymbol{x}_t}/\twon{\boldsymbol{x}_t}\le 10^{-6}$ or after $5000$ iterations.
PGD and SHGD use the same settings as HTGD.
For ANM and EMaC, we use the interior-point solver SDPT3 \cite{toh2012implementation} within CVX \cite{cvx}.
We solve the dual formulation of ANM to reduce computation time.

\begin{figure*}[t]
	\centering
	\subfigure[HTGD]{\includegraphics[width=3.8cm]{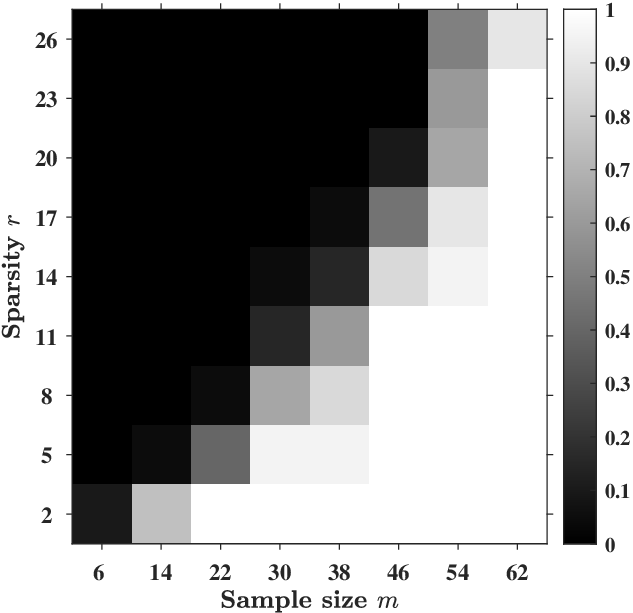}}
	\hspace{0.5cm}
	\subfigure[PWGD \cite{cho2016fast}]{\includegraphics[width=3.8cm]{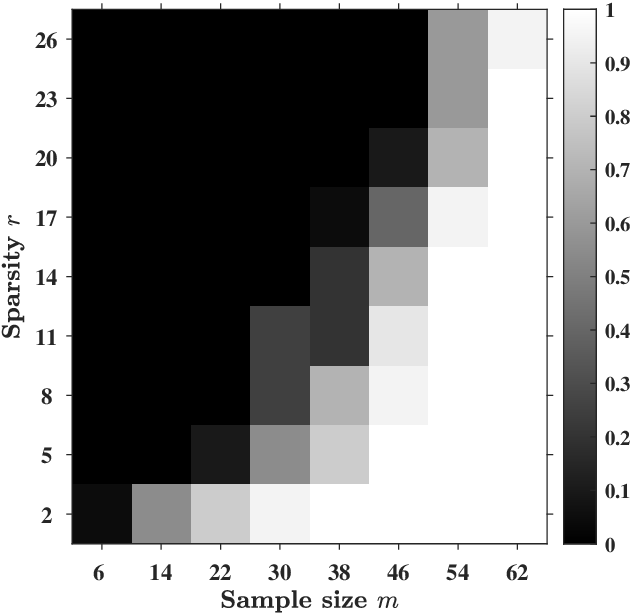}}
	\hspace{0.5cm}
	\subfigure[PGD \cite{cai2018spectral}]{\includegraphics[width=3.8cm]{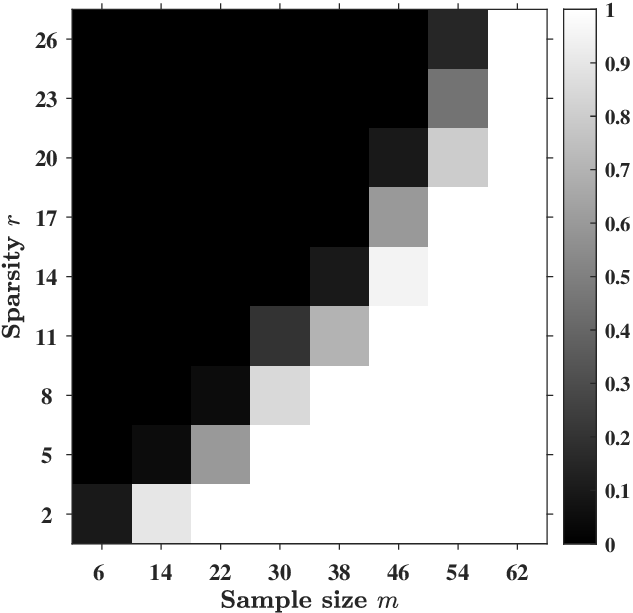}}

	\subfigure[SHGD \cite{li2024projected}]{\includegraphics[width=3.8cm]{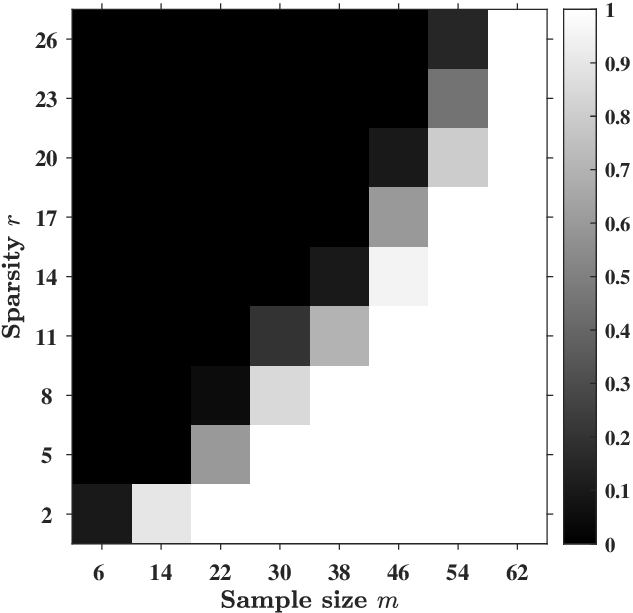}}
	\hspace{0.5cm}
	\subfigure[EMaC \cite{chen2014robust}]{\includegraphics[width=3.8cm]{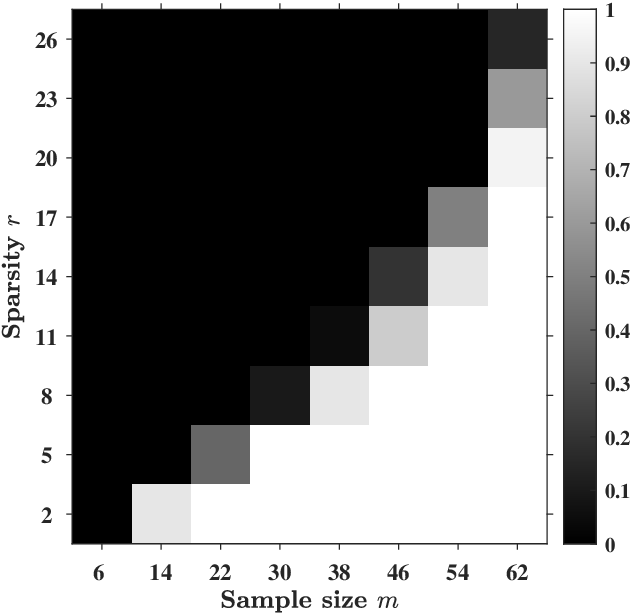}}
	\hspace{0.5cm}
	\subfigure[ANM \cite{tang2013compressed}]{\includegraphics[width=3.8cm]{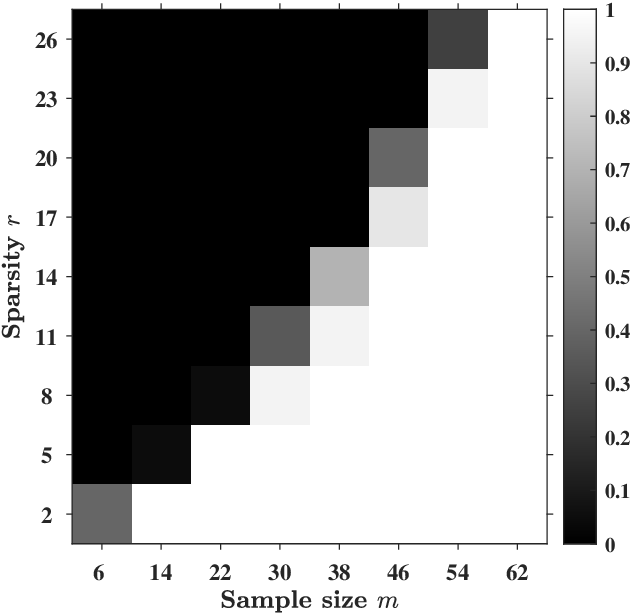}}
	\caption{Comparisons of phase transition for frequencies with separation. White means complete success and black means complete failure.}
	\label{fig:PhaseFig_spaced}
\end{figure*}

\begin{figure*}[t]
	\centering
	\subfigure[HTGD]{\includegraphics[width=3.8cm]{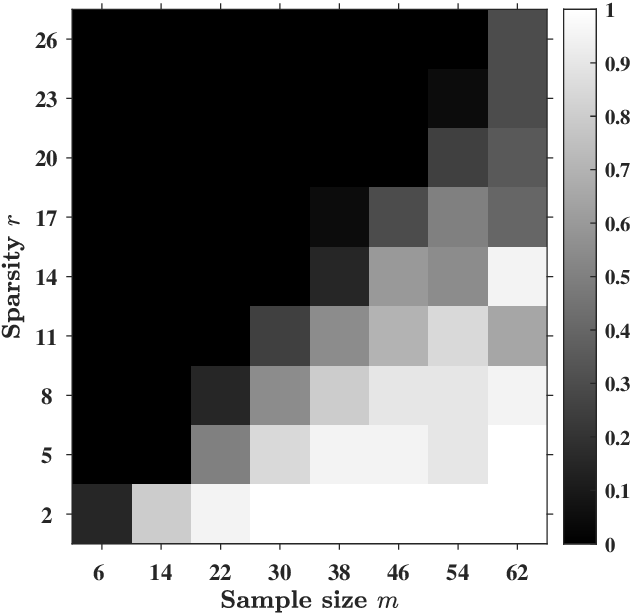}}
	\hspace{0.5cm}
	\subfigure[PWGD \cite{cho2016fast}]{\includegraphics[width=3.8cm]{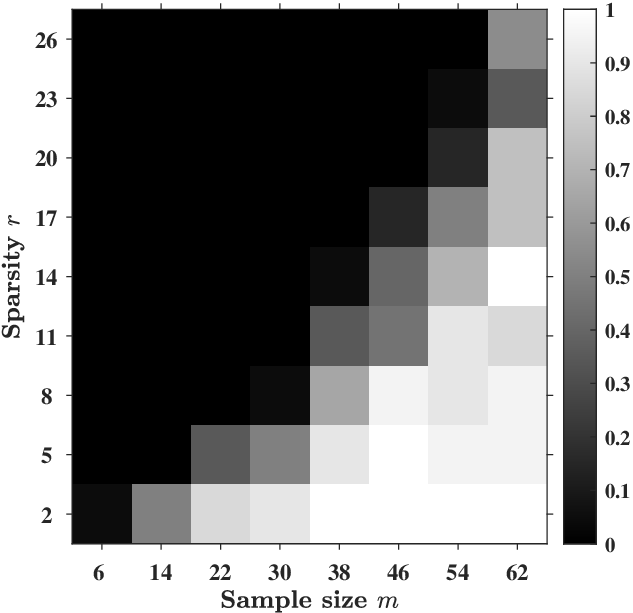}}
	\hspace{0.5cm}
	\subfigure[PGD \cite{cai2018spectral}]{\includegraphics[width=3.8cm]{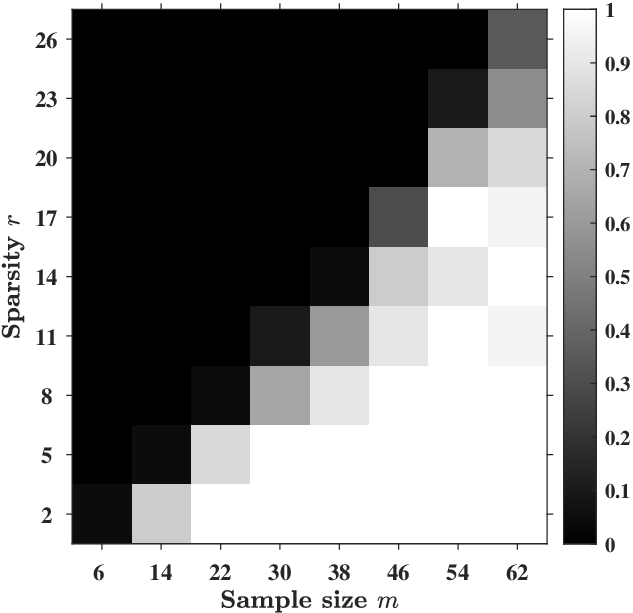}}

	\subfigure[SHGD \cite{li2024projected}]{\includegraphics[width=3.8cm]{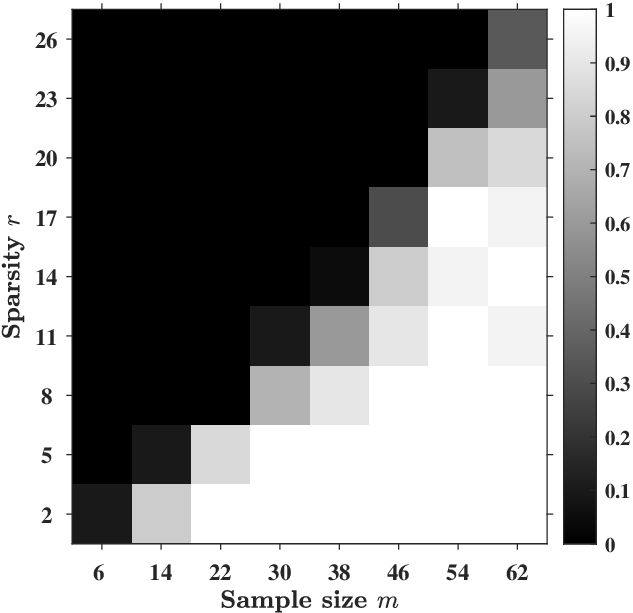}}
	\hspace{0.5cm}
	\subfigure[EMaC \cite{chen2014robust}]{\includegraphics[width=3.8cm]{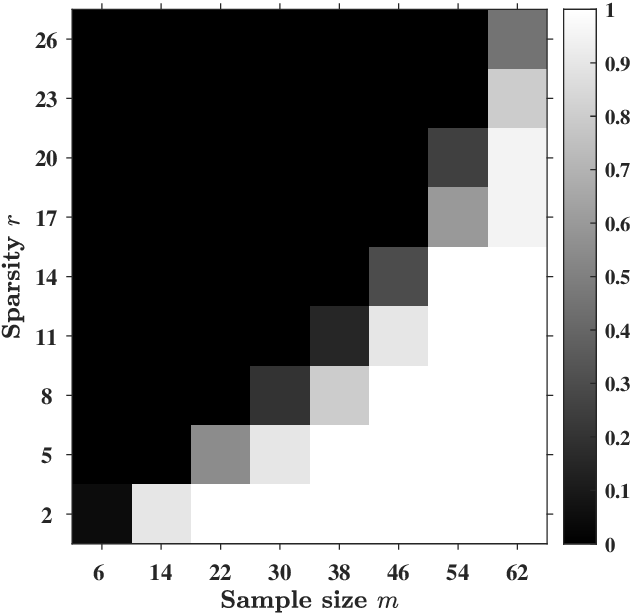}}
	\hspace{0.5cm}
	\subfigure[ANM \cite{tang2013compressed}]{\includegraphics[width=3.8cm]{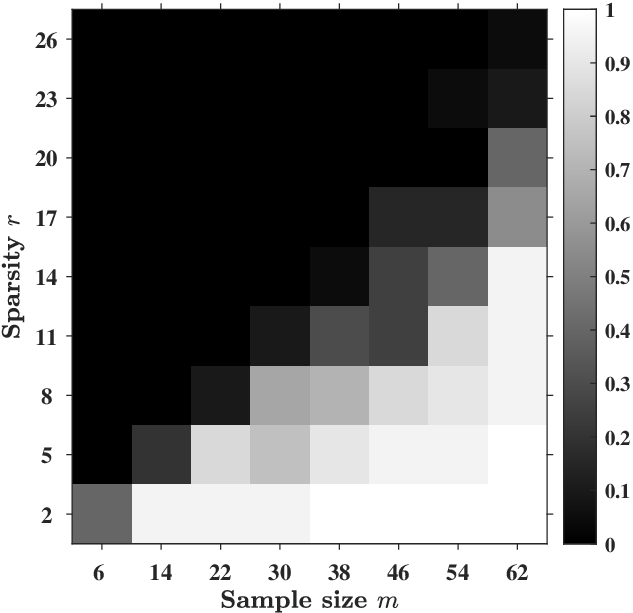}}
	\caption{Comparisons of phase transition for frequencies without separation. White means complete success and black means complete failure.}
	\label{fig:PhaseFig_random}
\end{figure*}

\subsection{Phase Transition} \label{sec:phase}
We study the signal recovery performance of HTGD in terms of phase transition.
Specifically, we consider a spectrally sparse signal of length $N=65$, from which $m$ elements are randomly observed. A number $r$ of frequencies $\lbra{f_k^\star}$ are randomly generated with a minimum separation of $1.5/N$ or without a separation. The amplitudes $\lbra{s_k^\star}$ are defined as $s_k^\star = \sbra{0.5+\abs{b_k}}e^{ \mathrm{i} 2\pi \phi_k}$, where $b_k$ follows a standard normal distribution and $\phi_k$ follows a standard uniform distribution.
We say that the signal is successfully recovered by a method if the normalized mean squared error (NMSE) $\norm{\widehat{\boldsymbol{x}} - \boldsymbol{x}_\star }_2^2 / \norm{\boldsymbol{x}_\star}_2^2 \le 10^{-6}$, where $\widehat{\boldsymbol{x}}$ is the recovered signal.
The success rate is calculated by averaging over $20$ Monte Carlo trials for each combination $\sbra{m,r}$, where we consider $m \in \lbra{6,14,\ldots,62}$ and $r \in \lbra{2,5,\ldots,26}$.

In Figure \ref{fig:PhaseFig_spaced}, with a minimum frequency separation, HTGD outperforms PWGD and EMaC and performs comparably to ANM.
It also outperforms PGD and SHGD when $m=54$ and $r\ge23$.
This shows the practical value of exploiting the undamped structure for recovery at larger ranks.

In Figure \ref{fig:PhaseFig_random}, without a minimum frequency separation, HTGD outperforms PWGD and ANM. Moreover, HTGD exhibits a similar region of complete failure to PGD, SHGD, and EMaC, but a broader transition region toward complete success. Closely spaced frequencies can make accurate initialization difficult, which may explain the broader transition region.

\begin{figure*}[t]
	\centering
	\subfigure {\includegraphics[width=6.3cm]{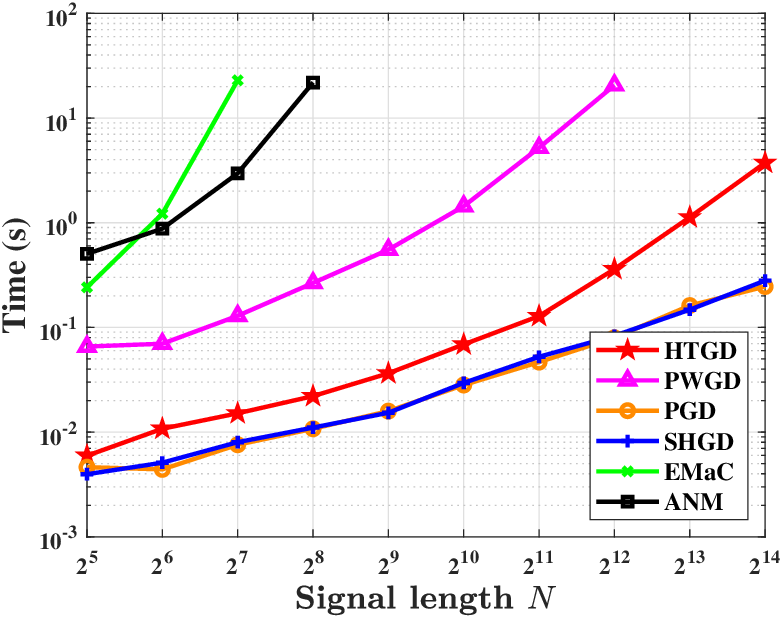} }
	\subfigure {\includegraphics[width=6.3cm]{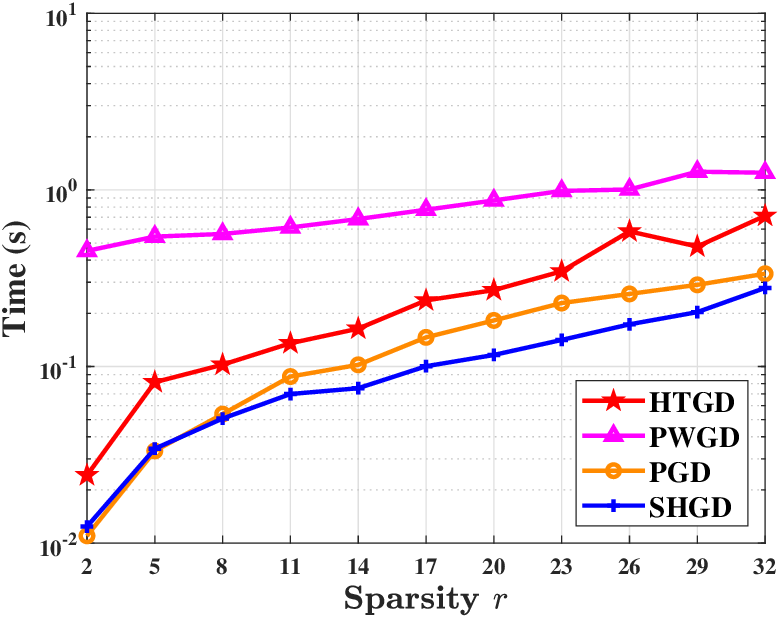} }
	\caption{\emph{Left}: Computational time vs signal length $N$. \emph{Right}: Computational time vs sparsity $r$.}
	\label{fig:time}
\end{figure*}

\subsection{Computational Time}
We test the computational efficiency of HTGD under different signal lengths and levels of sparsity, respectively.
In particular, we randomly generate $r$ frequencies with a minimum separation of $1.5/N$ and set the number of observed samples $m = \lfloor 0.8N \rfloor$. We first fix $r=3$ and vary the signal length $N = 2^j$ for $j \in \lbra{5,6,\ldots,14}$. Then we fix $N=512$ and vary the sparsity $r$ over the range $\lbra{2,5,\ldots,32}$. ANM and EMaC are omitted for large $N$ due to their high computational cost.

To ensure fair comparisons, each method is executed twice. The first run acts as a warm-up to mitigate caching and compilation effects in MATLAB, while the second run's timing is recorded for analysis.
Figure \ref{fig:time} reports the average computational over $50$ Monte Carlo trials in which all compared methods successfully recover the signal.
HTGD is substantially faster than PWGD, EMaC, and ANM, suggesting its efficiency for large-scale problems.
Its runtime is higher than that of PGD and SHGD owing to the additional computations associated with the Toeplitz constraint.

\begin{figure*}[h]
	\centering
	\subfigure {\includegraphics[width=6.3cm]{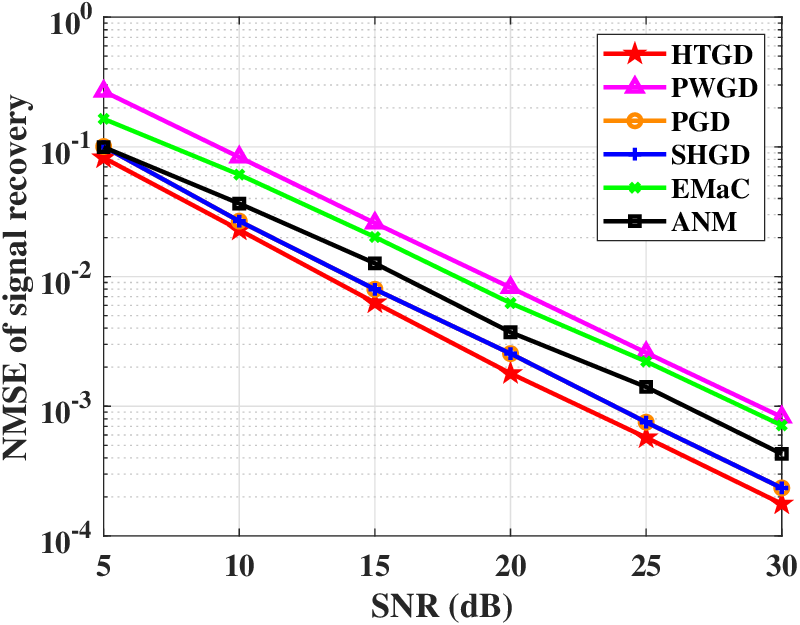} }
	\subfigure {\includegraphics[width=6.2cm]{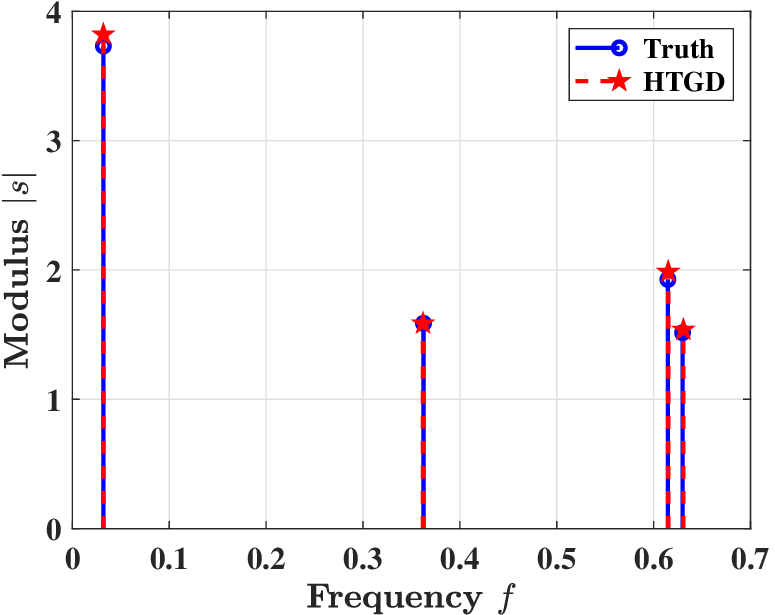}  }
	\caption{\emph{Left}: NMSE of signal recovery versus SNR. \emph{Right}: Parameter estimation for SNR $=20$dB.}
	\label{fig:Noisy}
\end{figure*}

\subsection{Robustness to Noise}
We evaluate the performance of HTGD under additive noise with signal length $N=65$, sample size $m=50$, and $r=4$ frequencies.
The frequencies are generated randomly without imposing a minimum separation.
We add complex white Gaussian noise $\boldsymbol{\varepsilon}$ to the observations $\mathcal{P}_\Omega(\boldsymbol{x}_\star)$.
The signal-to-noise ratio (SNR) is defined as $\mathrm{SNR}=10\log_{10}(\twon{\mathcal{P}_\Omega(\boldsymbol{x}_\star)}^2/\twon{\boldsymbol{\varepsilon}}^2)$ and ranges from $5$ to $30$ dB.
For ANM and EMaC, we constrain the squared norm of the data residual to be no greater than the known noise energy $\twon{\boldsymbol{\varepsilon}}^2$.

Figure \ref{fig:Noisy} shows the recovery NMSE averaged over $50$ trials and the estimated frequencies and amplitude magnitudes from a single trial.
HTGD achieves lower NMSE than the other methods, and its estimated frequencies and amplitude magnitudes closely match the ground truth.

\section{Conclusion} \label{sec:conclusion}
In this paper, we proposed a low-rank factorization approach to spectral super-resolution based on the Hankel-Toeplitz model. We developed the HTGD algorithm with a tailored initialization and an efficient implementation. Our theoretical analysis establishes linear convergence to the true signal with high probability under incoherence and suitable sample size conditions. Numerical experiments further demonstrate the effectiveness and computational efficiency of HTGD compared with existing methods.

\appendix

\section{Comparison with Hankel Matrix Factorization Methods} \label{append:Hankel}
PGD \cite{cai2018spectral} and SHGD \cite{li2024projected} are based on low-rank Hankel matrix factorization.
Both methods replace the signal set $S_0$ with
\equs{
	S_\text{H}
	:= \lbra{\boldsymbol{x}\in\mathbb{C}^N: \rank\sbra{\mathcal{H}\boldsymbol{x}}
		\le r}
}
and consider the weighted least-squares problem
\equ{
	\min_{\boldsymbol{x}} \inp{\mathcal{P}_\Omega\mathcal{D}(\boldsymbol{x}-\boldsymbol{x}_\star),\mathcal{D}(\boldsymbol{x}-\boldsymbol{x}_\star)}, \quad \st \boldsymbol{x}\in S_\text{H}.
	\label{eq:H}
}

PGD uses the asymmetric factorization $\mathcal{H}\boldsymbol{x}=\boldsymbol{Z}_1\boldsymbol{Z}_2^H$, with $\boldsymbol{Z}_1,\boldsymbol{Z}_2\in\mathbb{C}^{n\times r}$, and considers
\equs{
	\begin{split}
		\min_{\boldsymbol{Z}_1,\boldsymbol{Z}_2}\quad
		& \frac1p \inp{
			\mathcal{P}_\Omega\mathcal{G}^*(\boldsymbol{Z}_1\boldsymbol{Z}_2^H-\mathcal{G}\boldsymbol{z}_\star),
			\mathcal{G}^*(\boldsymbol{Z}_1\boldsymbol{Z}_2^H-\mathcal{G}\boldsymbol{z}_\star)
		} \\
		& \quad + \frobn{(\mathcal{I}-\mathcal{G}\mathcal{G}^*)(\boldsymbol{Z}_1\boldsymbol{Z}_2^H)}^2
		+ \frac{\lambda}{2}\frobn{\boldsymbol{Z}_1^H\boldsymbol{Z}_1-\boldsymbol{Z}_2^H\boldsymbol{Z}_2}^2,
	\end{split}
}
where $\lambda>0$ controls the balancing regularizer.

SHGD uses the symmetric factorization $\mathcal{H}\boldsymbol{x}=\boldsymbol{Z}\boldsymbol{Z}^T$, with $\boldsymbol{Z}\in\mathbb{C}^{n\times r}$, and considers
\equs{
	\min_{\boldsymbol{Z}} \frac{1}{4p}\inp{
		\mathcal{P}_\Omega\mathcal{G}^*(\boldsymbol{Z}\boldsymbol{Z}^T-\mathcal{G}\boldsymbol{z}_\star),
		\mathcal{G}^*(\boldsymbol{Z}\boldsymbol{Z}^T-\mathcal{G}\boldsymbol{z}_\star)
	}
	+ \frac14\frobn{(\mathcal{I}-\mathcal{G}\mathcal{G}^*)(\boldsymbol{Z}\boldsymbol{Z}^T)}^2.
}
Unlike the objectives of PGD and SHGD, our objective function $f(\boldsymbol{Z})$ in \eqref{eq:objective} includes a penalty for deviations of $\boldsymbol{Z}\boldsymbol{Z}^H$ from Toeplitz structure.

To compare the underlying signal sets, we introduce
\equs{
	S_1
	:= \lbra{\boldsymbol{x}\in\mathbb{C}^N: x_j
		= \sum_{k=1}^r s_k e^{-\tau_k j} e^{-\mathrm{i}2\pi f_k j}, \ f_k\in[0,1), \ s_k\in\mathbb{C}, \ \tau_k\in\mathbb{R}}.
}
The set $S_1$ allows exponentially decaying or growing components.
Setting $\tau_k=0$ for all $k$ recovers $S_0$, so $S_0\subseteq S_1$.
Each component contributes a Hankel matrix of rank at most one, which gives $S_1\subseteq S_\text{H}$.
Together with Theorem \ref{thm:t1}, these inclusions yield
\equs{
	S_\text{MF}
	= S_\text{HT}
	= S_0
	\subseteq S_1
	\subseteq S_\text{H}.
}
Thus, PGD and SHGD relax the undamped signal model by using $S_\text{H}$, whereas our HTGD preserves it exactly through $S_\text{MF}=S_0$.

The following example shows that partial observations allow unique recovery of an undamped signal within $S_\text{MF}=S_0$, whereas the low-rank Hankel formulation over $S_\text{H}$ admits infinitely many global minimizers corresponding to incorrect reconstructions.

\begin{example}
	\label{ex:toeplitz_identifiability}
	Let $N=5$ and $r=2$, and suppose that only the entries indexed by $\Omega=\lbra{0,1,2}$ are observed.
	Consider the signal
	\equs{
		\boldsymbol{x}_\star
		= (1,1,0,-1,-1)^T.
	}
	It belongs to $S_0$, since
	\equs{
		x_{\star,j}
		= \frac{1-\mathrm{i}/\sqrt{3}}{2}e^{\mathrm{i}\frac{\pi}{3}j}
		+ \frac{1+\mathrm{i}/\sqrt{3}}{2}e^{-\mathrm{i}\frac{\pi}{3}j},
		\qquad j=0,\ldots,4.
	}

	\begin{enumerate}
		\item \emph{Unique signal recovery under the Hankel-Toeplitz formulation \eqref{eq:objective}.}
		Since $f(\boldsymbol{Z})\ge0$ and $f(\boldsymbol{Z}_\star)=0$, every global minimizer of \eqref{eq:objective} has zero sampling loss and satisfies both structural constraints.
		By $S_\text{MF}=S_0$, its reconstructed signal belongs to $S_0$ and matches the observations.
		Therefore, it suffices to show that $\boldsymbol{x}_\star$ is the only such signal.

		A single exponential satisfying $x_0=x_1=1$ would have $x_2=1$, contradicting the observations.
		Any signal in $S_0$ matching the observations must therefore have two distinct unit-modulus nodes $\lambda_1,\lambda_2$ and admit a representation $x_j=c_1\lambda_1^j+c_2\lambda_2^j$.
		Direct expansion gives
		\equs{
			(\lambda_1+\lambda_2)x_1-\lambda_1\lambda_2x_0
			= c_1\lambda_1^2+c_2\lambda_2^2
			= x_2.
		}
		Substituting $x_0=x_1=1$ and $x_2=0$ yields $\lambda_1+\lambda_2=\lambda_1\lambda_2$.
		Dividing by $\lambda_1\lambda_2$ gives $\lambda_1^{-1}+\lambda_2^{-1}=1$.
		Since $\abs{\lambda_k}=1$, taking complex conjugates yields $\lambda_1+\lambda_2=1$, and hence $\lambda_1\lambda_2=1$.
		Thus, the two nodes are $e^{\mathrm{i}\pi/3}$ and $e^{-\mathrm{i}\pi/3}$.
		The first two observations uniquely determine the corresponding amplitudes, yielding $\boldsymbol{x}_\star$.
		Therefore, every global minimizer of \eqref{eq:objective} reconstructs $\boldsymbol{x}_\star$.

		\item \emph{Nonunique and potentially incorrect signal recovery under the low-rank Hankel formulation \eqref{eq:H}.}
		For every $q\in(0,1]$, consider
		\equs{
			\boldsymbol{x}(q)
			= (1,1,0,-q,-q^2)^T.
		}
		These signals match the observations and have Hankel matrices $\mathcal{H}\boldsymbol{x}(q)$ of rank two.
		Hence, every $\boldsymbol{x}(q)$ belongs to $S_\text{H}$ and attains zero objective value in \eqref{eq:H}.
		The choice $q=1$ gives $\boldsymbol{x}_\star$, while every $q\in(0,1)$ gives a distinct incorrect completion.
		Thus, \eqref{eq:H} admits infinitely many global minimizers corresponding to incorrect completions, even though $\boldsymbol{x}_\star$ is also a global minimizer.
		Consequently, attaining the global minimum of \eqref{eq:H} does not guarantee exact recovery of $\boldsymbol{x}_\star$.
	\end{enumerate}
\end{example}

\section{Proof of Lemma \ref{lem:SVD_alignment}} \label{append:SVD_alignment}
For any $\boldsymbol{O}\in\mathcal{O}_r$,
\equs{
	\frobn{\boldsymbol{Z}-\boldsymbol{Z}_\star\boldsymbol{O}}^2
	=\frobn{\boldsymbol{Z}}^2+\frobn{\boldsymbol{Z}_\star}^2
	-2\tr ( \boldsymbol{O}^T\operatorname{Re}(\boldsymbol{Z}_\star^H\boldsymbol{Z}) ).
}
Thus finding an optimal alignment is equivalent to maximizing the trace.
We have
\equs{
	\tr( \boldsymbol{O}^T\operatorname{Re}(\boldsymbol{Z}_\star^H\boldsymbol{Z}) )
	=\sum_{i=1}^r\boldsymbol{\Lambda}_{ii}(\boldsymbol{O}_1^T\boldsymbol{O}\boldsymbol{O}_2)_{ii}
	\le\tr\sbra{\boldsymbol{\Lambda}}.
}
Here, the equality uses the SVD, and the inequality uses that each diagonal entry of the orthogonal matrix $\boldsymbol{O}_1^T\boldsymbol{O}\boldsymbol{O}_2$ is at most one.
Equality holds for $\boldsymbol{O}=\boldsymbol{O}_1\boldsymbol{O}_2^T$, proving optimality.
For this choice,
\equs{
	\operatorname{Re}\sbra{(\boldsymbol{Z}_\star\boldsymbol{O})^H(\boldsymbol{Z}-\boldsymbol{Z}_\star\boldsymbol{O})}
	=\boldsymbol{O}_2\boldsymbol{\Lambda}\boldsymbol{O}_2^T
	-\boldsymbol{O}^T\operatorname{Re}(\boldsymbol{Z}_\star^H\boldsymbol{Z}_\star)\boldsymbol{O}.
}
Both terms on the right are symmetric, which proves the claim.

\section{Proof of Lemma \ref{lem:curvature}} \label{append:kernel}

\begin{lemma}[{\cite[Lemma 3]{yang2016vandermonde}}] \label{lem:diagonal}
	Let $\boldsymbol{A}\in\mathbb{C}^{n\times r}$ be a Vandermonde matrix
	with distinct nodes on the unit circle, where $r<n$.
	If $\boldsymbol{A}\boldsymbol{C}\boldsymbol{A}^H$ is Toeplitz for some
	$\boldsymbol{C}\in\mathbb{C}^{r\times r}$, then $\boldsymbol{C}$ is diagonal.
\end{lemma}

To show $\alpha_\star > 0$, it suffices to show that for $\boldsymbol{\Delta} \in \mathcal{D}_\star$,
\equs{
	\frobn{\boldsymbol{Z}_\star\boldsymbol{\Delta}^T+\boldsymbol{\Delta}\boldsymbol{Z}_\star^T}^2
	+\frobn{(\mathcal{I}-\mathcal{W}\mathcal{W}^*)(\boldsymbol{Z}_\star\boldsymbol{\Delta}^H+\boldsymbol{\Delta}\boldsymbol{Z}_\star^H)}^2 = 0
}
implies that $\boldsymbol{\Delta} = \boldsymbol{0}$.
It follows that

\begin{align}
	\boldsymbol{Z}_\star\boldsymbol{\Delta}^T+\boldsymbol{\Delta}\boldsymbol{Z}_\star^T
	& = \boldsymbol{0},  \label{eq:k1} \\
	\boldsymbol{Z}_\star\boldsymbol{\Delta}^H+\boldsymbol{\Delta}\boldsymbol{Z}_\star^H
	& \text{ is Toeplitz}, \label{eq:k2} \\
	\operatorname{Re}(\boldsymbol{Z}_\star^H\boldsymbol{\Delta})
	& \text{ is symmetric}. \label{eq:k3}
\end{align}

Eq. \eqref{eq:k1} and the full row rank of $\boldsymbol{Z}_\star^T$ give
\equs{
	\operatorname{range}(\boldsymbol{\Delta})
	=\operatorname{range}(\boldsymbol{\Delta}\boldsymbol{Z}_\star^T)
	=\operatorname{range}(\boldsymbol{Z}_\star\boldsymbol{\Delta}^T)
	\subseteq\operatorname{range}(\boldsymbol{Z}_\star).
}
Thus, we have
\equ{
	\boldsymbol{\Delta}=\boldsymbol{Z}_\star\boldsymbol{C} \qquad \text{for some }  \boldsymbol{C}\in\mathbb{C}^{r\times r}. \label{eq:D}
}
Putting \eqref{eq:D} into \eqref{eq:k1} gives $\boldsymbol{Z}_\star ( \boldsymbol{C}+\boldsymbol{C}^T) \boldsymbol{Z}_\star^T =\boldsymbol{0}$, and thus
\equ{
	\boldsymbol{C}+\boldsymbol{C}^T=\boldsymbol{0}. \label{eq:CCT}
}
This implies $\boldsymbol{C}_{kk}=0$ for $k=1,\ldots,r$.

Moreover, putting \eqref{eq:D} into \eqref{eq:k2} and using $\boldsymbol{Z}_\star = \boldsymbol{A}_n(\boldsymbol{f}^\star) \, \diag\sbra{ \sqrt{\boldsymbol{s}^\star} }$ yields that
\equs{
	\boldsymbol{A}_n(\boldsymbol{f}^\star) \, \diag ( \sqrt{\boldsymbol{s}^\star} ) ( \boldsymbol{C}^H + \boldsymbol{C} ) \, \overline{\diag ( \sqrt{\boldsymbol{s}^\star} ) } \boldsymbol{A}_n^H(\boldsymbol{f}^\star) \quad  \text{is Toeplitz}.
}
Since the frequencies are distinct and $r<n$, it follows from Lemma \ref{lem:diagonal} that $$\diag ( \sqrt{\boldsymbol{s}^\star} ) ( \boldsymbol{C}^H + \boldsymbol{C} ) \, \overline{\diag ( \sqrt{\boldsymbol{s}^\star} ) }$$ is diagonal. Every $s_k^\star$ is nonzero, so $\diag\sbra{ \sqrt{\boldsymbol{s}^\star} }$ is invertible and $\boldsymbol{C}^H + \boldsymbol{C}$ is diagonal.
Combining this with $\boldsymbol{C}_{kk}=0$ gives
\equ{
	\boldsymbol{C} + \boldsymbol{C}^H = \boldsymbol{0}. \label{eq:CCH}
}

It follows from \eqref{eq:CCT} and \eqref{eq:CCH} that $\boldsymbol{C}$ is real. Then
\equs{
	\begin{split}
		\frobn{\boldsymbol{\Delta}}^2
		& = \operatorname{Re}\tr\sbra{\boldsymbol{C}^H\boldsymbol{Z}_\star^H\boldsymbol{\Delta}} \\
		& = \tr\sbra{\boldsymbol{C}^T\operatorname{Re}(\boldsymbol{Z}_\star^H\boldsymbol{\Delta})} \\
		& = \tr\sbra{ \operatorname{Re}(\boldsymbol{Z}_\star^H\boldsymbol{\Delta}) \boldsymbol{C} } \\
		& = -\tr\sbra{\boldsymbol{C}^T\operatorname{Re}(\boldsymbol{Z}_\star^H\boldsymbol{\Delta})} \\
		& = 0,
	\end{split}
}
Here, the first equality uses \eqref{eq:D}, the second uses that $\boldsymbol{C}$ is real, the third uses the symmetry in \eqref{eq:k3}, and the fourth uses \eqref{eq:CCT}.
Thus $\boldsymbol{\Delta}=\boldsymbol{0}$. Hence, $\alpha_\star>0$.

For the upper bound of $\alpha_\star$, each of the two Frobenius norms in \eqref{eq:alpha} is at most $2\twon{\boldsymbol{Z}_\star}\frobn{\boldsymbol{\Delta}}$.
Squaring and adding proves $\alpha_\star\le8\twon{\boldsymbol{Z}_\star}^2$.

\section{Proof of Proposition \ref{prop:initialization}} \label{append:ESPRIT}
Recall the initialization in \eqref{eq:init}.
Since $\boldsymbol{L}_0$ and $\mathcal{H}\boldsymbol{x}_\star$ have rank at most $r$, we have
\equ{
	\frobn{\boldsymbol{L}_0-\mathcal{H}\boldsymbol{x}_\star}
	\le\sqrt{2r}\twon{\boldsymbol{L}_0-\mathcal{H}\boldsymbol{x}_\star}
	\le C\sigma_1r\sqrt{\frac{\mu\log n}{m}}
	\le\rho\sigma_r. \label{eq:initialization_matrix_error}
}
Here the second inequality follows from \cite[Lemma 2]{cai2019fast} with probability at least $1-\frac13 n^{-2}$ provided $m\ge C\mu r\log n$, and the last uses the assumption $m\ge C\mu r^2\kappa^2\rho^{-2}\log n$.

It remains to choose $\rho$ so that \eqref{eq:initialization_matrix_error} implies the factor bound \eqref{eq:Z0}.
We establish this by showing that
\equs{
	\dist(\boldsymbol{Z}_0,\boldsymbol{Z}_\star)
	\longrightarrow 0
	\quad\text{as}\quad
	\frobn{\boldsymbol{L}_0-\mathcal{H}\boldsymbol{x}_\star}
	\longrightarrow 0.
}

Since $\sigma_r>0$, the leading $r$-dimensional left singular subspace of $\boldsymbol{L}_0$ converges to that of $\mathcal{H}\boldsymbol{x}_\star$ as $\frobn{\boldsymbol{L}_0-\mathcal{H}\boldsymbol{x}_\star}\longrightarrow0$ by \cite[Theorem 5]{yang2023nonasymptotic}.
Since $r<n$ and the true frequencies are distinct, \cite[Lemma 12]{yang2023nonasymptotic} then implies convergence of the ESPRIT frequency estimates modulo one, up to a permutation.
We use the corresponding ordering for the estimated frequencies, amplitudes, and factor columns, which leaves $\dist(\boldsymbol{Z}_0,\boldsymbol{Z}_\star)$ unchanged.
Consequently,
\equs{
	\frobn{\boldsymbol{A}(\boldsymbol{f}_0)-\boldsymbol{A}(\boldsymbol{f}^\star)}
	\longrightarrow 0.
}

Since $\boldsymbol{x}_0=\mathcal{D}^{-1}\mathcal{G}^*\boldsymbol{L}_0\to\boldsymbol{x}_\star$ and $\boldsymbol{A}(\boldsymbol{f}^\star)$ has full column rank, the amplitude least-squares fit is unique for sufficiently small perturbations and satisfies
\equs{
	\boldsymbol{s}_0
	= \boldsymbol{A}(\boldsymbol{f}_0)^\dagger\boldsymbol{x}_0
	\longrightarrow
	\boldsymbol{A}(\boldsymbol{f}^\star)^\dagger\boldsymbol{x}_\star
	= \boldsymbol{s}^\star.
}
Because every $s^\star_k$ is nonzero, the signs of $\sqrt{s_{0,k}}$ can be chosen so that they converge to $\sqrt{s^\star_k}$.
Hence there is a diagonal real orthogonal matrix $\boldsymbol{O}_0$, with diagonal entries in $\lbra{-1,1}$, such that
\equs{
	\boldsymbol{Z}_0\boldsymbol{O}_0
	= \boldsymbol{A}_n(\boldsymbol{f}_0)
	\diag{\sbra{\sqrt{\boldsymbol{s}_0}}}\boldsymbol{O}_0
	\longrightarrow
	\boldsymbol{A}_n(\boldsymbol{f}^\star)
	\diag{ ( \sqrt{\boldsymbol{s}^\star} ) }
	= \boldsymbol{Z}_\star.
}
It follows that
\equs{
	\dist(\boldsymbol{Z}_0,\boldsymbol{Z}_\star)
	\le \frobn{\boldsymbol{Z}_0\boldsymbol{O}_0-\boldsymbol{Z}_\star}
	\longrightarrow 0.
}

Since $\alpha_\star>0$, we can choose $\rho\in(0,1)$, depending only on the true signal, so that every $\boldsymbol{L}_0$ of rank at most $r$ satisfying
$\frobn{\boldsymbol{L}_0-\mathcal{H}\boldsymbol{x}_\star}\le\rho\sigma_r$
produces an initializer with
$\dist(\boldsymbol{Z}_0,\boldsymbol{Z}_\star)\le\sqrt{\alpha_\star}/16$.
Combining this choice with \eqref{eq:initialization_matrix_error} proves the proposition.

\section{Proof of Lemma \ref{lem:tangent_isometry}}
\label{append:tangent_isometry}
For $\boldsymbol{X}\in T_\star$,
\equ{
	\frac1p\inp{\mathcal{P}_\Omega\mathcal{G}^*\boldsymbol{X},\mathcal{G}^*\boldsymbol{X}}
	+\frobn{(\mathcal{I}-\mathcal{G}\mathcal{G}^*)\boldsymbol{X}}^2
	=\frobn{\boldsymbol{X}}^2
	+\inp{\boldsymbol{X},
		\mathcal{P}_{T_\star}\mathcal{G}(p^{-1}\mathcal{P}_\Omega-\mathcal{I})
		\mathcal{G}^*\mathcal{P}_{T_\star}\boldsymbol{X}}, \label{eq:pgx}
}
where we use the orthogonality of $\mathcal{G}\mathcal{G}^*$.
Moreover,
\equ{
	\abs{\inp{\boldsymbol{X},
			\mathcal{P}_{T_\star}\mathcal{G}(p^{-1}\mathcal{P}_\Omega-\mathcal{I})
			\mathcal{G}^*\mathcal{P}_{T_\star}\boldsymbol{X}}}
	\le
	\twon{\mathcal{P}_{T_\star}\mathcal{G}(p^{-1}\mathcal{P}_\Omega-\mathcal{I})
		\mathcal{G}^*\mathcal{P}_{T_\star}}
	\frobn{\boldsymbol{X}}^2. \label{eq:abs}
}
Thus, we need to use the following sampling estimate.
\begin{lemma}[{\cite[Lemma 5]{cai2019fast}}{\cite[Lemma 3]{chen2014robust}}]
	\label{lem:ACHA_sampling}
	Let $\boldsymbol{U},\boldsymbol{V}\in\mathbb{C}^{n\times r}$ have orthonormal columns, define $
	\mathcal{S} := \{ \boldsymbol{U}\boldsymbol{B}^H+\boldsymbol{C}\boldsymbol{V}^H: \boldsymbol{B},\boldsymbol{C}\in\mathbb{C}^{n\times r} \},$
	and $\mathcal{P}_{\mathcal{S}}$ be the orthogonal projection onto $\mathcal{S}$.
	Suppose that, for every $0\le a<N$,
	\equs{
		\frobn{\boldsymbol{U}\boldsymbol{U}^H\mathcal{G}\boldsymbol{e}_a}^2 \le\frac{\mu r}{n}
		\quad \text{ and } \quad \frobn{(\mathcal{G}\boldsymbol{e}_a)\boldsymbol{V}\boldsymbol{V}^H}^2 \le\frac{\mu r}{n}.
	}
	If $m\ge C\mu r\log n$ for a sufficiently large universal constant $C$, then, with probability at least $1- \frac{1}{3} n^{-2}$,
	\equs{
		\twon{\mathcal{P}_{\mathcal{S}}\mathcal{G}(p^{-1}\mathcal{P}_\Omega-\mathcal{I})\mathcal{G}^*\mathcal{P}_{\mathcal{S}}}
		\le C\sqrt{\frac{\mu r\log n}{m}}.
	}
\end{lemma}

We first identify $\mathcal{S}$ with $T_\star$.
Set $
	\boldsymbol{U}
	=\boldsymbol{A}_n(\boldsymbol{f}) ( \boldsymbol{A}^H_n(\boldsymbol{f}) \boldsymbol{A}_n(\boldsymbol{f}) )^{-1/2}
$
and $
	\boldsymbol{V}
	=\overline{\boldsymbol{U}}.
$
These matrices have orthonormal columns and satisfy
$\operatorname{range}(\boldsymbol{U})=\operatorname{range}(\boldsymbol{Z}_\star)$
and
$\operatorname{range}(\boldsymbol{V})=\operatorname{range}(\overline{\boldsymbol{Z}_\star})$.
Changing bases within these spaces gives
\equs{
	\mathcal{S}
	=\lbra{\boldsymbol{Z}_\star\boldsymbol{B}^H+\boldsymbol{C}\boldsymbol{Z}_\star^T:
		\boldsymbol{B},\boldsymbol{C}\in\mathbb{C}^{n\times r}}
	=T_\star.
}
We next verify the projection assumptions.
We have
\equ{
	\begin{split}
		\frobn{\boldsymbol{U}\boldsymbol{U}^H\mathcal{G}\boldsymbol{e}_a}^2
		=\frobn{\boldsymbol{U}^H\mathcal{G}\boldsymbol{e}_a}^2
		& =\frac1{\omega_a}
		\sum_{\substack{i+j=a\\0\le i,j<n}}
		\twon{\boldsymbol{e}_i^T\boldsymbol{U}}^2 \\
		& \le \max_{0\le\ell<n}\twon{\boldsymbol{e}_\ell^T\boldsymbol{U}}^2 \\
		& \le \max_{0\le\ell<n}\twon{\boldsymbol{e}_\ell^T \boldsymbol{A}_n(\boldsymbol{f}) }^2
		\twon{ \sbra{ \boldsymbol{A}_n(\boldsymbol{f})^H \boldsymbol{A}_n(\boldsymbol{f}) }^{-1}} \\
		& \le\frac{\mu r}{n}.
	\end{split}
	\label{eq:row_incoherence}
}
Here, the last inequality uses $\mu$-incoherence and $\| \boldsymbol{e}_j^T  \boldsymbol{A}_n(\boldsymbol{f}) \|_2^2=r$.
The same argument with $\boldsymbol{V}=\overline{\boldsymbol{U}}$ gives
$\frobn{(\mathcal{G}\boldsymbol{e}_a)\boldsymbol{V}\boldsymbol{V}^H}^2\le\mu r/n$.

Therefore, Lemma \ref{lem:ACHA_sampling} applies with $\mathcal{S}=T_\star$. Under $m\ge C\mu r\log n$ with $C$ sufficiently large,
\equs{
	\twon{\mathcal{P}_{T_\star}\mathcal{G}(p^{-1}\mathcal{P}_\Omega-\mathcal{I})
		\mathcal{G}^*\mathcal{P}_{T_\star}}
	\le\frac12
}
holds with probability at least $1-\frac13 n^{-2}$.
Substituting this bound into \eqref{eq:abs} and then into \eqref{eq:pgx} completes the proof.

\section{Proof of Lemma \ref{lem:remainder}}
\label{append:remainder}

\begin{lemma}[{\cite[Lemma 5]{cai2018spectral}}]
	\label{lem:Lem5_cai2018spectral}
	Let $\Omega=\{a_k\}_{k=1}^m$ consist of independent uniform samples from $\{0,\ldots,N-1\}$, where $N=2n-1$, $n\ge2$, and $p=m/N$.
	If $m\ge C\log n$ for a sufficiently large
	universal constant $C$, then, with probability at least $1- \frac{1}{3} n^{-2}$,
	\equs{
		\frac1p\sum_{k=1}^m
		\sum_{\substack{i+j=a_k\\0\le i,j<n}}u_i u_j
		\le\onen{\boldsymbol{u}}^2
		+C_1 N\sqrt{\frac{\log n}{m}}\twon{\boldsymbol{u}}^2
	}
	simultaneously for all $\boldsymbol{u}\in\mathbb{R}^n$ with nonnegative entries, where $C_1$ is a universal constant.
\end{lemma}

We have
\equ{
	\begin{split}
		\frac1p
		\inp{\mathcal{P}_\Omega\mathcal{G}^*(\boldsymbol{\Delta}\boldsymbol{\Delta}^T),
			\mathcal{G}^*(\boldsymbol{\Delta}\boldsymbol{\Delta}^T)}
		& = \frac1p\sum_{k=1}^m \frac1{\omega_{a_k}}
		\Biggl|
			\sum_{\substack{i+j=a_k, 0\le i,j<n}}
			\boldsymbol{e}_i^T\boldsymbol{\Delta}\boldsymbol{\Delta}^T\boldsymbol{e}_j
		\Biggr|^2 \\
		& \le \frac1p\sum_{k=1}^m
		\sum_{\substack{i+j=a_k\\0\le i,j<n}}
		\twon{\boldsymbol{e}_i^T\boldsymbol{\Delta}}^2
		\twon{\boldsymbol{e}_j^T\boldsymbol{\Delta}}^2 \\
		&\le\frobn{\boldsymbol{\Delta}}^4
		+CN\sqrt{\frac{\log n}{m}}
		\twoinfn{\boldsymbol{\Delta}}^2\frobn{\boldsymbol{\Delta}}^2\\
		&\le\frobn{\boldsymbol{\Delta}}^4
		+C\frobn{\boldsymbol{Z}_\star}^2
		\sqrt{\frac{\log n}{m}}\frobn{\boldsymbol{\Delta}}^2\\
		&\le\frobn{\boldsymbol{\Delta}}^4
		+\frac{\alpha_\star}{256}\frobn{\boldsymbol{\Delta}}^2\\
		&\le\frac{\alpha_\star}{128}\frobn{\boldsymbol{\Delta}}^2. \label{eq:pgDelta}
	\end{split}
}
Here, the first inequality follows from Cauchy-Schwarz inequality.
The second follows from Lemma \ref{lem:Lem5_cai2018spectral} where we set $u_i= \| \boldsymbol{e}_i^T\boldsymbol{\Delta} \|_2^2$ and use
\equs{
	\onen{\boldsymbol{u}}
	=\frobn{\boldsymbol{\Delta}}^2,
	\qquad
	\twon{\boldsymbol{u}}^2
	=\sum_{i=0}^{n-1}\twon{\boldsymbol{e}_i^T\boldsymbol{\Delta}}^4
	\le\twoinfn{\boldsymbol{\Delta}}^2\frobn{\boldsymbol{\Delta}}^2.
}
The third inequality in \eqref{eq:pgDelta} holds since
\equs{
	\twoinfn{\boldsymbol{\Delta}}
	\le\twoinfn{\boldsymbol{Z}}+\twoinfn{\boldsymbol{Z}_\star\boldsymbol{O}}
	\le\frac{2 \frobn{\boldsymbol{Z}_0} +\frobn{\boldsymbol{Z}_\star}}{\sqrt n}
	\le\frac{4 \frobn{\boldsymbol{Z}_\star} }{\sqrt n},
}
where the second inequality uses $\boldsymbol{Z} \in \mathcal{C}$ and the third uses $\frobn{\boldsymbol{Z}_0} \le \frac{5}{4} \frobn{\boldsymbol{Z}_\star}$, resulting from \eqref{eq:dist_upper} and $\dist(\boldsymbol{Z}_0,\boldsymbol{Z}_\star) \ge \frobn{\boldsymbol{Z}_0} - \frobn{\boldsymbol{Z}_\star}$.

The fourth inequality in \eqref{eq:pgDelta} follows from the assumption $m
\ge C \mu ^2r^2\kappa^2 \sigma_r^2 \alpha_\star^{-2} \log n$ and
\equs{
	\frobn{\boldsymbol{Z}_\star}^2
	=n\sum_{k=1}^r\abs{s_k^\star}
	\le nr\twon{ \diag\sbra{ \boldsymbol{s}^\star } }
	\le nr \frac{\sigma_1}{\sigma_r^2(\boldsymbol{A}_n(\boldsymbol{f}^\star) )}
	\le\mu r\sigma_1
	=\mu r\kappa\sigma_r,
}
where the second inequality uses
\equs{
	\sigma_1
	= \sigma_1(\boldsymbol{A}_n(\boldsymbol{f}^\star) \, \diag(\boldsymbol{s}^\star) \boldsymbol{A}^T_n(\boldsymbol{f}^\star) )
	\ge \sigma_r^2(\boldsymbol{A}_n(\boldsymbol{f}^\star)) \twon{\diag\sbra{ \boldsymbol{s}^\star }}
}
and the third uses $\mu $-incoherence $\sigma_r^2(\boldsymbol{A}_n(\boldsymbol{f}^\star)) = \sigma_r(\boldsymbol{A}^H_n(\boldsymbol{f}^\star) \boldsymbol{A}_n(\boldsymbol{f}^\star) ) \ge n / \mu$.

The last inequality in \eqref{eq:pgDelta} uses $\frobn{\boldsymbol{\Delta}} = \text{dist}(\boldsymbol{Z},\boldsymbol{Z}_\star) \le \sqrt{\alpha_\star} / 16$.

Moreover,
\equs{
	\begin{split}
		\frobn{(\mathcal{I}-\mathcal{G}\mathcal{G}^*)(\boldsymbol{\Delta}\boldsymbol{\Delta}^T)}^2
		+\frobn{(\mathcal{I}-\mathcal{W}\mathcal{W}^*)(\boldsymbol{\Delta}\boldsymbol{\Delta}^H)}^2
		& \le\frobn{\boldsymbol{\Delta}\boldsymbol{\Delta}^T}^2
		+\frobn{\boldsymbol{\Delta}\boldsymbol{\Delta}^H}^2\\
		& \le2\frobn{\boldsymbol{\Delta}}^4 \\
		& \le\frac{\alpha_\star}{128}\frobn{\boldsymbol{\Delta}}^2,
	\end{split}
}
completing the proof.

\section{Proof of Lemma \ref{lem:f_Delta}} \label{append:f_Delta}
Recall that we write $\boldsymbol{Z}_\star\boldsymbol{O}$ as $\boldsymbol{Z}_\star$, let $\boldsymbol{\Delta}=\boldsymbol{Z}-\boldsymbol{Z}_\star$, and have $\boldsymbol{\Delta} \in \mathcal{D}_\star$.
To show the lower bound of $f(\boldsymbol{Z})$, we have
\equs{
	\begin{split}
		& 2f(\boldsymbol{Z}) \\
		& =\frac1p\sum_{k=1}^m\abs{\mbra{\mathcal{G}^*(\boldsymbol{Z}\boldsymbol{Z}^T-\boldsymbol{Z}_\star\boldsymbol{Z}_\star^T)}_{a_k}}^2
		+\frobn{(\mathcal{I}-\mathcal{G}\mathcal{G}^*)(\boldsymbol{Z}\boldsymbol{Z}^T-\boldsymbol{Z}_\star\boldsymbol{Z}_\star^T)}^2 \\
		& \quad+\frobn{(\mathcal{I}-\mathcal{W}\mathcal{W}^*)(\boldsymbol{Z}\boldsymbol{Z}^H-\boldsymbol{Z}_\star\boldsymbol{Z}_\star^H)}^2 \\
		& \ge\frac34 \Biggl[
		\frac1p\sum_{k=1}^m\abs{\mbra{\mathcal{G}^*(\boldsymbol{Z}_\star\boldsymbol{\Delta}^T+\boldsymbol{\Delta}\boldsymbol{Z}_\star^T)}_{a_k}}^2
		+\frobn{(\mathcal{I}-\mathcal{G}\mathcal{G}^*)(\boldsymbol{Z}_\star\boldsymbol{\Delta}^T+\boldsymbol{\Delta}\boldsymbol{Z}_\star^T)}^2 \\
		& \qquad\quad+\frobn{(\mathcal{I}-\mathcal{W}\mathcal{W}^*)(\boldsymbol{Z}_\star\boldsymbol{\Delta}^H+\boldsymbol{\Delta}\boldsymbol{Z}_\star^H)}^2 \Biggr] \\
		& \quad-3 \mbra{
		\frac1p\sum_{k=1}^m\abs{\mbra{\mathcal{G}^*(\boldsymbol{\Delta}\boldsymbol{\Delta}^T)}_{a_k}}^2
		+\frobn{(\mathcal{I}-\mathcal{G}\mathcal{G}^*)(\boldsymbol{\Delta}\boldsymbol{\Delta}^T)}^2 +\frobn{(\mathcal{I}-\mathcal{W}\mathcal{W}^*)(\boldsymbol{\Delta}\boldsymbol{\Delta}^H)}^2 } \\
		& \ge\frac38\frobn{\boldsymbol{Z}_\star\boldsymbol{\Delta}^T+\boldsymbol{\Delta}\boldsymbol{Z}_\star^T}^2
		+\frac34\frobn{(\mathcal{I}-\mathcal{W}\mathcal{W}^*)(\boldsymbol{Z}_\star\boldsymbol{\Delta}^H+\boldsymbol{\Delta}\boldsymbol{Z}_\star^H)}^2 -\frac{3\alpha_\star}{64}\frobn{\boldsymbol{\Delta}}^2 \\
		& \ge\frac{\alpha_\star}{4}\frobn{\boldsymbol{\Delta}}^2.
	\end{split}
}
Here, the equality uses \eqref{eq:objective}, $\Omega = \{a_k\}_{k=1}^m$, and $\mathcal{G}\boldsymbol{z}_\star = \boldsymbol{Z}_\star\boldsymbol{Z}_\star^T$, the first inequality uses $(a+b)^2 \ge \frac{3}{4}a^2 - 3 b^2$ with the following decompositions
\equs{
	\begin{split}
		\boldsymbol{Z}\boldsymbol{Z}^T-\boldsymbol{Z}_\star\boldsymbol{Z}_\star^T
		& =\boldsymbol{Z}_\star\boldsymbol{\Delta}^T+\boldsymbol{\Delta}\boldsymbol{Z}_\star^T+\boldsymbol{\Delta}\boldsymbol{\Delta}^T,\\
		\boldsymbol{Z}\boldsymbol{Z}^H-\boldsymbol{Z}_\star\boldsymbol{Z}_\star^H
		& =\boldsymbol{Z}_\star\boldsymbol{\Delta}^H+\boldsymbol{\Delta}\boldsymbol{Z}_\star^H+\boldsymbol{\Delta}\boldsymbol{\Delta}^H,
	\end{split}
}
the second uses Lemma \ref{lem:tangent_isometry} and Lemma \ref{lem:remainder}, and the last uses the definition of $\alpha_\star$ in \eqref{eq:alpha}.

For the upper bound, the same decompositions give
\equs{
\begin{split}
2f(\boldsymbol{Z})
& \le\frac94\frobn{\boldsymbol{Z}_\star\boldsymbol{\Delta}^T+\boldsymbol{\Delta}\boldsymbol{Z}_\star^T}^2
+\frac32\frobn{(\mathcal{I}-\mathcal{W}\mathcal{W}^*)(\boldsymbol{Z}_\star\boldsymbol{\Delta}^H+\boldsymbol{\Delta}\boldsymbol{Z}_\star^H)}^2
+\frac{3\alpha_\star}{64}\frobn{\boldsymbol{\Delta}}^2\\
& \le15\twon{\boldsymbol{Z}_\star}^2\frobn{\boldsymbol{\Delta}}^2
+\frac{3\alpha_\star}{64}\frobn{\boldsymbol{\Delta}}^2\\
& \le16\twon{\boldsymbol{Z}_\star}^2\frobn{\boldsymbol{\Delta}}^2.
\end{split}
}
Here, the first inequality uses $(a+b)^2 \le \frac{3}{2}a^2 + 3b^2$, Lemma \ref{lem:tangent_isometry}, and Lemma \ref{lem:remainder}, and the last uses Lemma \ref{lem:curvature}.

\section{Proof of Lemma \ref{lem:grad_align}} \label{append:grad_align}
It follows from \eqref{eq:directional} that
\equ{
	\begin{split}
		\inp{\nabla f(\boldsymbol{Z}),\boldsymbol{\Delta}}
		& =2f(\boldsymbol{Z})+\frac1p\inp{\mathcal{P}_\Omega \mathcal{G}^*(\boldsymbol{Z}\boldsymbol{Z}^T - \mathcal{G}\boldsymbol{z}_\star ),
		\mathcal{G}^*(\boldsymbol{\Delta}\boldsymbol{\Delta}^T)}\\
		& \quad+\inp{(\mathcal{I}-\mathcal{G}\mathcal{G}^*)(\boldsymbol{Z}\boldsymbol{Z}^T),
		(\mathcal{I}-\mathcal{G}\mathcal{G}^*)(\boldsymbol{\Delta}\boldsymbol{\Delta}^T)}\\
		& \quad+\inp{(\mathcal{I}-\mathcal{W}\mathcal{W}^*)(\boldsymbol{Z}\boldsymbol{Z}^H),
		(\mathcal{I}-\mathcal{W}\mathcal{W}^*)(\boldsymbol{\Delta}\boldsymbol{\Delta}^H)}.
	\end{split} \label{eq:cross_terms}
}
Here, the equality follows from the decompositions
\equs{
	\begin{split}
		\boldsymbol{Z}\boldsymbol{\Delta}^T+\boldsymbol{\Delta}\boldsymbol{Z}^T
		& =\boldsymbol{Z}\boldsymbol{Z}^T-\boldsymbol{Z}_\star\boldsymbol{Z}_\star^T+\boldsymbol{\Delta}\boldsymbol{\Delta}^T, \\
		\boldsymbol{Z}\boldsymbol{\Delta}^H+\boldsymbol{\Delta}\boldsymbol{Z}^H
		& =\boldsymbol{Z}\boldsymbol{Z}^H-\boldsymbol{Z}_\star\boldsymbol{Z}_\star^H+\boldsymbol{\Delta}\boldsymbol{\Delta}^H,
	\end{split}
}
$\boldsymbol{Z}_\star\boldsymbol{Z}_\star^T = \mathcal{G}\boldsymbol{z}_\star$, and \eqref{eq:objective}.
Then, \eqref{eq:cross_terms} gives
\equs{
	\begin{split}
		& \abs{\inp{\nabla f(\boldsymbol{Z}),\boldsymbol{\Delta}}-2f(\boldsymbol{Z})} \\
		& \le\sqrt{2f(\boldsymbol{Z})} \, \Biggl[
		\frac1p \inp{\mathcal{P}_\Omega\mathcal{G}^*(\boldsymbol{\Delta}\boldsymbol{\Delta}^T),\mathcal{G}^*(\boldsymbol{\Delta}\boldsymbol{\Delta}^T)}\\
		& \qquad +\frobn{(\mathcal{I}-\mathcal{G}\mathcal{G}^*)(\boldsymbol{\Delta}\boldsymbol{\Delta}^T)}^2
		+\frobn{(\mathcal{I}-\mathcal{W}\mathcal{W}^*)(\boldsymbol{\Delta}\boldsymbol{\Delta}^H)}^2\Biggr]^{1/2}\\
		& \le\sqrt{2f(\boldsymbol{Z})}\sqrt{\frac{\alpha_\star}{64}}\frobn{\boldsymbol{\Delta}} \\
		& \le\frac12f(\boldsymbol{Z}).
	\end{split}
}
Here, the first inequality follows from the Cauchy-Schwarz inequality, the second uses Lemma \ref{lem:remainder}, and the third uses Lemma \ref{lem:f_Delta}.
Hence $\inp{\nabla f(\boldsymbol{Z}),\boldsymbol{\Delta}}\ge\frac32f(\boldsymbol{Z})$.

\section{Proof of Lemma \ref{lem:grad_norm}}
\label{append:grad_norm}

Fix any direction $\boldsymbol{D}\in\mathbb{C}^{n\times r}$.
For each index $a$, Cauchy-Schwarz gives
\equs{
	\begin{split}
		\abs{\mbra{\mathcal{G}^*(\boldsymbol{Z}\boldsymbol{D}^T)}_a}^2
		\le\sum_{i+j=a}\abs{\boldsymbol{e}_i^T\boldsymbol{Z}\boldsymbol{D}^T\boldsymbol{e}_j}^2
		\le\sum_{i+j=a}\twon{\boldsymbol{e}_i^T\boldsymbol{Z}}^2
		\twon{\boldsymbol{e}_j^T\boldsymbol{D}}^2
		\le\twoinfn{\boldsymbol{Z}}^2\frobn{\boldsymbol{D}}^2.
	\end{split}
}
Summing over the sampled indices and using $m/p=N$ yields
\equ{
	\frac1p\sum_{k=1}^m
	\abs{\mbra{\mathcal{G}^*(\boldsymbol{Z}\boldsymbol{D}^T)}_{a_k}}^2
	\le N\twoinfn{\boldsymbol{Z}}^2\frobn{\boldsymbol{D}}^2.
	\label{eq:gZD}
}
Transposition gives the same bound for $\boldsymbol{D}\boldsymbol{Z}^T$.

Consequently,
\equs{
	\begin{split}
		\abs{\inp{\nabla f(\boldsymbol{Z}),\boldsymbol{D}}}^2
		& \le2f(\boldsymbol{Z}) \, \Biggl[
		\frac1p\sum_{k=1}^m
		\abs{\mbra{\mathcal{G}^*(\boldsymbol{Z}\boldsymbol{D}^T+\boldsymbol{D}\boldsymbol{Z}^T)}_{a_k}}^2 \\
		& \qquad+\frobn{(\mathcal{I}-\mathcal{G}\mathcal{G}^*)
			(\boldsymbol{Z}\boldsymbol{D}^T+\boldsymbol{D}\boldsymbol{Z}^T)}^2 \\
		& \qquad+\frobn{(\mathcal{I}-\mathcal{W}\mathcal{W}^*)
			(\boldsymbol{Z}\boldsymbol{D}^H+\boldsymbol{D}\boldsymbol{Z}^H)}^2 \Biggr] \\
		& \le f(\boldsymbol{Z})\mbra{8N\twoinfn{\boldsymbol{Z}}^2
			+16\twon{\boldsymbol{Z}}^2}\frobn{\boldsymbol{D}}^2 \\
		& \le(8N+16n)f(\boldsymbol{Z})
		\twoinfn{\boldsymbol{Z}}^2\frobn{\boldsymbol{D}}^2\\
		& \le128f(\boldsymbol{Z})\frobn{\boldsymbol{Z}_0}^2\frobn{\boldsymbol{D}}^2.
	\end{split}
}
Here, the first inequality follows from \eqref{eq:directional}, with $\boldsymbol{\Delta}$ replaced by $\boldsymbol{D}$, and the Cauchy-Schwarz inequality.
The second uses \eqref{eq:gZD}.
The third uses $\twon{\boldsymbol{Z}}^2\le\frobn{\boldsymbol{Z}}^2\le n\twoinfn{\boldsymbol{Z}}^2$, and the last uses $N<2n$ and $\boldsymbol{Z} \in \mathcal{C}$.
Taking the supremum over $\frobn{\boldsymbol{D}}=1$ completing the proof.

\bibliographystyle{plain}
\bibliography{HTGD}

@article{yang2023nonasymptotic,
	title={Nonasymptotic performance analysis of {ESPRIT and spatial-smoothing ESPRIT}},
	author={Yang, Zai},
	journal={IEEE Transactions on Information Theory},
	volume={69},
	number={1},
	pages={666--681},
	year={2023},
	publisher={IEEE}
}

@article{prony1795essai,
	author  = {de Prony, Gaspard Riche},
	title   = {Essai exp{\'e}rimental et analytique sur les lois de la dilatabilit{\'e} des fluides {\'e}lastiques},
	journal = {Journal de l'{\'E}cole Polytechnique},
	volume  = {2},
	pages   = {24--76},
	year    = {1795}
}

@article{cai2026spectral,
	title={Spectral compressed sensing via structured matrix optimization},
	author={Cai, Jian-Feng and Wu, Xunmeng and Yang, Zai and You, Juntao},
	journal={Handbook of Statistics},
	volume={54},
	pages={91--118},
	year={2026},
	publisher={Elsevier}
}

@article{wu2026superfast,
	title={Superfast Spectral Compressed Sensing with Quadratic Convergence},
	author={Wu, Xunmeng and Cai, Jian-Feng and Xu, Zongben and Yang, Zai},
	journal={arXiv preprint arXiv:2610.21068},
	year={2026}
}

@article{wu2026lifted,
	title={Lifted Restricted Isometry Property and Fast Algorithm for Spectral Compressed Sensing With Near-Optimal Sample Complexity},
	author={Wu, Xunmeng and Cai, Jian-Feng and Xu, Zongben and Yang, Zai},
	journal={arXiv preprint arXiv:2610.18032},
	year={2026}
}

@article{wang2025quotient,
	title={Quotient Manifold Optimization for Spectral Compressed Sensing},
	author={Wang, Wenlong and Huang, Wen and Yang, Zai},
	journal={arXiv preprint arXiv:2511.19108},
	year={2025}
}

@article{candes2012exact,
	title={Exact matrix completion via convex optimization},
	author={Candes, Emmanuel and Recht, Benjamin},
	journal={Communications of the ACM},
	volume={55},
	number={6},
	pages={111--119},
	year={2012},
	publisher={ACM New York, NY, USA}
}

@article{chao2017semidefinite,
	title={Semidefinite representations of gauge functions for structured low-rank matrix decomposition},
	author={Chao, Hsiao-Han and Vandenberghe, Lieven},
	journal={SIAM Journal on Optimization},
	volume={27},
	number={3},
	pages={1362--1389},
	year={2017},
	publisher={SIAM}
}

@article{fazel2013hankel,
	title={Hankel matrix rank minimization with applications to system identification and realization},
	author={Fazel, Maryam and Pong, Ting Kei and Sun, Defeng and Tseng, Paul},
	journal={SIAM Journal on Matrix Analysis and Applications},
	volume={34},
	number={3},
	pages={946--977},
	year={2013},
	publisher={SIAM}
}

@article{wu2024multichannel,
	title={Multichannel frequency estimation with constant amplitude via convex structured low-rank approximation},
	author={Wu, Xunmeng and Yang, Zai and Xu, Zongben},
	journal={SIAM Journal on Matrix Analysis and Applications},
	volume={45},
	number={3},
	pages={1643--1668},
	year={2024},
	publisher={SIAM}
}

@article{candes2014towards,
	title={Towards a mathematical theory of super-resolution},
	author={Cand{\`e}s, Emmanuel J and Fernandez-Granda, Carlos},
	journal={Communications on Pure and Applied Mathematics},
	volume={67},
	number={6},
	pages={906--956},
	year={2014},
	publisher={Wiley Online Library}
}

@article{stoica2005spectral,
	title={Spectral analysis of signals},
	author={Stoica, Petre and Moses, Randolph L},
	journal={Pearson Prentice Hall Upper Saddle River, NJ},
	year={2005}
}

@incollection{yang2018sparse,
	title={Sparse methods for direction-of-arrival estimation},
	author={Yang, Zai and Li, Jian and Stoica, Petre and Xie, Lihua},
	booktitle={Academic Press Library in Signal Processing, Volume 7},
	pages={509--581},
	year={2018},
	publisher={Elsevier}
}

@book{tse2005fundamentals,
	title={Fundamentals of wireless communication},
	author={Tse, David and Viswanath, Pramod},
	year={2005},
	publisher={Cambridge University Press}
}

@article{liao2016music,
	title={{MUSIC} for single-snapshot spectral estimation: Stability and super-resolution},
	author={Liao, Wenjing and Fannjiang, Albert},
	journal={Applied and Computational Harmonic Analysis},
	volume={40},
	number={1},
	pages={33--67},
	year={2016},
	publisher={Elsevier}
}

@article{roy1986esprit,
	title={{ESPRIT}--A subspace rotation approach to estimation of parameters of cisoids in noise},
	author={Roy, Robert and Paulraj, Arogyaswami and Kailath, Thomas},
	journal={IEEE Transactions on Acoustics, Speech, and Signal Processing},
	volume={34},
	number={5},
	pages={1340--1342},
	year={1986},
	publisher={IEEE}
}

@article{hua1990matrix,
	title={Matrix pencil method for estimating parameters of exponentially damped/undamped sinusoids in noise},
	author={Hua, Yingbo and Sarkar, Tapan K},
	journal={IEEE Transactions on Acoustics, Speech, and Signal Processing},
	volume={38},
	number={5},
	pages={814--824},
	year={1990},
	publisher={IEEE}
}

@article{tang2013compressed,
	title={Compressed sensing off the grid},
	author={Tang, Gongguo and Bhaskar, Badri Narayan and Shah, Parikshit and Recht, Benjamin},
	journal={IEEE Transactions on Information Theory},
	volume={59},
	number={11},
	pages={7465--7490},
	year={2013},
	publisher={IEEE}
}

@article{caratheodory1911zusammenhang,
	title={{\"U}ber den Zusammenhang der Extremen von harmonischen Funktionen mit ihren Koeffizienten und {\"u}ber den Picard-Landau’schen Satz},
	author={Carath{\'e}odory, Constantin and Fej{\'e}r, Leopold},
	journal={Rendiconti del Circolo Matematico di Palermo (1884-1940)},
	volume={32},
	number={1},
	pages={218--239},
	year={1911},
	publisher={Springer}
}

@article{chen2014robust,
	title={Robust Spectral Compressed Sensing via Structured Matrix Completion},
	author={Chen, Yuxin and Chi, Yuejie},
	journal={IEEE Transactions on Information Theory},
	volume={10},
	number={60},
	pages={6576--6601},
	year={2014}
}

@article{andersson2014new,
	title={A new frequency estimation method for equally and unequally spaced data},
	author={Andersson, Fredrik and Carlsson, Marcus and Tourneret, Jean-Yves and Wendt, Herwig},
	journal={IEEE Transactions on Signal Processing},
	volume={62},
	number={21},
	pages={5761--5774},
	year={2014},
	publisher={IEEE}
}

@article{cai2018spectral,
	title={Spectral compressed sensing via projected gradient descent},
	author={Cai, Jian-Feng and Wang, Tianming and Wei, Ke},
	journal={SIAM Journal on Optimization},
	volume={28},
	number={3},
	pages={2625--2653},
	year={2018},
	publisher={SIAM}
}

@article{li2024projected,
	title={Projected Gradient Descent for Spectral Compressed Sensing via Symmetric {Hankel} Factorization},
	author={Li, Jinsheng and Cui, Wei and Zhang, Xu},
	journal={IEEE Transactions on Signal Processing},
	year={2024},
	volume={72},
	number={},
	pages={1590-1606},
	publisher={IEEE}
}

@article{cai2019fast,
	title={Fast and provable algorithms for spectrally sparse signal reconstruction via low-rank {Hankel} matrix completion},
	author={Cai, Jian-Feng and Wang, Tianming and Wei, Ke},
	journal={Applied and Computational Harmonic Analysis},
	volume={46},
	number={1},
	pages={94--121},
	year={2019},
	publisher={Elsevier}
}

@article{yang2024new,
	title={New low-rank optimization model and algorithms for spectral compressed sensing},
	author={Yang, Zai and Wu, Xunmeng and Xu, Zongben},
	journal={Science China Mathematics},
	volume={67},
	pages={2409--2432},
	year={2024},
	publisher={Springer}
}

@article{wu2022maximum,
	title={Maximum likelihood line spectral estimation in the signal domain: A rank-constrained structured matrix recovery approach},
	author={Wu, Xunmeng and Yang, Zai and Stoica, Petre and Xu, Zongben},
	journal={IEEE Transactions on Signal Processing},
	volume={70},
	pages={4156--4169},
	year={2022},
	publisher={IEEE}
}

@inproceedings{cho2016fast,
	title={Fast alternating projected gradient descent algorithms for recovering spectrally sparse signals},
	author={Cho, Myung and Cai, Jian-Feng and Liu, Suhui and Eldar, Yonina C and Xu, Weiyu},
	booktitle={International Conference on Acoustics, Speech and Signal Processing (ICASSP)},
	pages={4638--4642},
	year={2016},
	organization={IEEE}
}

@inproceedings{wu2023spectral,
	title={Spectral super-resolution on the unit circle via gradient descent},
	author={Wu, Xunmeng and Yang, Zai and Cai, Jian-Feng and Xu, Zongben},
	booktitle={IEEE International Conference on Acoustics, Speech and Signal Processing (ICASSP)},
	pages={1--5},
	year={2023},
	organization={IEEE}
}

@article{yang2016vandermonde,
	title={Vandermonde decomposition of multilevel {Toeplitz} matrices with application to multidimensional super-resolution},
	author={Yang, Zai and Xie, Lihua and Stoica, Petre},
	journal={IEEE Transactions on Information Theory},
	volume={62},
	number={6},
	pages={3685--3701},
	year={2016},
	publisher={IEEE}
}

@article{lu2015fast,
	title={A fast {SVD} for multilevel block {Hankel} matrices with minimal memory storage},
	author={Lu, Ling and Xu, Wei and Qiao, Sanzheng},
	journal={Numerical Algorithms},
	volume={69},
	number={4},
	pages={875--891},
	year={2015},
	publisher={Springer}
}

@article{toh2012implementation,
	title={On the implementation and usage of {SDPT3}--a {Matlab} software package for semidefinite-quadratic-linear programming, version 4.0},
	author={Toh, Kim-Chuan and Todd, Michael J and T{\"u}t{\"u}nc{\"u}, Reha H},
	journal={Handbook on Semidefinite, Conic and Polynomial Optimization},
	pages={715--754},
	year={2012},
	publisher={Springer}
}

@misc{cvx,
	author       = {Michael Grant and Stephen Boyd},
	title        = {{CVX}: Matlab Software for Disciplined Convex Programming, version 2.1},
	month        = mar,
	year         = 2014
}

\end{document}